\documentclass[10pt, reqno]{amsart}
\usepackage{macros}
\input{photo-figures.tex}
\usepackage{xurl}

\usepackage{subfiles}

\title[Nonergodic directions]{The Hausdorff dimension of nonergodic directions is $1/2$ on almost every translation surface}
\author[Gottlieb Fenves]{Inbo Gottlieb Fenves}
\address{University of Wisconsin-Madison, Madison, WI, U.S.}
\email{gottliebfenv@wisc.edu}
\date{December 15, 2026}

\begin{document}

\begin{abstract}
    We show that for any component $\Cc$ of a stratum of genus $g \ge 2$ translation surfaces and almost every $X \in \Cc$, the set of directions in which straight-line flow on $X$ is nonergodic has Hausdorff dimension $1/2$.
\end{abstract}

\maketitle

\setcounter{tocdepth}{1}
\tableofcontents
\setcounter{tocdepth}{2}

\section{Introduction}

Let $X = (M,\omega)$ be a translation surface. For each $\theta \in \S^1$, the foliation $\Im(e^{-i\theta}\omega) = 0$ induces an area-preserving flow $\varphi_\theta^t$ in direction $\theta$ on $X$. The set of \textit{nonergodic directions} $\NE(X) \subseteq \S^1$ is
\begin{equation*}
    \NE(X) = \left\{ \theta \in \S^1 : \text{$\varphi_\theta^t$ is not ergodic with respect to area} \right\}.
\end{equation*}
For any $X$, this set has Lebesgue measure zero by Kerckhoff-Masur-Smillie \cite{KerMasSmi}. In this paper, we prove a sharp Hausdorff dimension result for $\NE(X)$.

\begin{thm}\label{thm:NE}
    Suppose $\Cc$ is a component of a stratum of genus $g \ge 2$ translation surfaces. Then for almost every $X \in \Cc$,
    \begin{equation}\label{eq:NE12}
        \dim_H \NE(X) = \frac{1}{2},
    \end{equation}
    where $\dim_H$ denotes Hausdorff dimension.
\end{thm}

The upper bound $\dim_H \NE(X) \le \frac{1}{2}$ was shown by Masur \cite{Mas}; the goal of this paper is to establish the lower bound generically. 

From Theorem \ref{thm:NE} we derive a number of corollaries.

\begin{cor}\label{cor:NUEDiv}
    Given a surface $X \in \Cc$, let $\NUE(X)$ be the set of directions where straight-line flow is not uniquely ergodic, and let $\Div(X)$ be the set of directions $\theta$ for which the Teichm\"uller geodesic flow in direction $\theta$ at $X$ projects to a divergent trajectory in $\Mc_g$. Then for almost every $X \in \Cc$,
    \begin{equation*}
        \dim_H \NUE(X) = \dim_H \Div(X) = \frac{1}{2}.
    \end{equation*}
\end{cor}

\begin{cor}\label{cor:slicing}
    Let $\NE(\Cc) \subseteq \Cc$ be the set of surfaces $X$ which have nonergodic horizontal flow. Then $\dim_H \NE(\Cc) = \dim_\R \Cc - \frac{1}{2}$.
\end{cor}

Theorem \ref{thm:NE} also has consequences for interval exchange transformations (for definitions, see Section \ref{sec:IET}).

\begin{thm}\label{thm:IET}
    Let $\pi \in \Sym_d$ be an irreducible permutation of suspension genus $g \ge 2$. The set of nonergodic interval exchange transformations with permutation $\pi$ has Hausdorff codimension $\frac{1}{2}$.
\end{thm}

\subsection{Connection to the literature} Masur-Smillie \cite{MasSmi} showed that, for each connected component $\Cc$ of each stratum $\Hc(\kappa)$, there exists some $\delta_\Cc > 0$ for which $\dim_H \NE(X) = \delta_\Cc$ for generic $X \in \Cc$; Masur \cite{Mas} showed that $\dim_H\NE(X) \le \frac{1}{2}$ for \textit{every} translation surface $X$, and in particular that $\delta_\Cc \le \frac{1}{2}$; see also Al-Saqban-Apisa-Erchenko-Khalil-Mirzadeh-Uyanik \cite{ASAEKMU} for a strengthening of this upper bound. In the case $X_\lambda$ of two square tori glued along a vertical slit of height $\lambda$, Cheung \cite{Che} showed $\dim_H \NE(X_\lambda) = \frac{1}{2}$ whenever $\lambda$ is Diophantine; Cheung-Hubert-Masur \cite{CheHubMas} then showed $\dim_H \NE(X_\lambda) \in \{0,\frac{1}{2}\}$ for \textit{every} $\lambda$, with the value depending on the Diophantine approximation properties of the slit $\lambda$. Athreya-Chaika \cite{AthCha} showed $\delta_{\Hc(2)} = \frac{1}{2}$ using Rauzy-Veech induction, and Chaika-Masur \cite{ChaMas} extended this to show $\delta_\Cc = \frac{1}{2}$ whenever $\Cc$ is hyperelliptic. Recently, Wei \cite{Wei} used effective equidistribution of Lindenstrauss-Mohammadi-Yang \cite{LinMohYan} to show $\delta_\Cc = \frac{1}{2}$ when $\Cc = \Hc_{\odd}(2l,2l)$ or $\Hc_{\nonhyp}(2l-1,2l-1)$. Theorem \ref{thm:NE} shows $\delta_\Cc = \frac{1}{2}$ for every component $\Cc$, and therefore fully describes the Hausdorff dimension of nonergodic directions on a \textit{generic} surface.

\subsection{Outline and organization}

Necessary background is reviewed in Section \ref{sec:background}, and a detailed outline of the proof is given in Section \ref{sec:outline}.

In Section \ref{sec:shrinkingtargets}, we relate the construction of nonergodic directions to a \textit{shrinking target problem} by locating a family of targets near the boundary which can be used to produce nonergodic flow directions. The primary difficulty lies in moving from one target to the next repeatedly, as our construction will necessarily condition on sets of vanishingly small measure. We deal with this difficulty in Section \ref{sec:independence} by using the \textit{spectral gap} of the $\SL_2(\R)$-action on moduli space (Proposition \ref{prop:effcounting}), as well as proving a measure transfer estimate (Lemma \ref{lemma:transfermeasest}). Both of these estimates are facilitated by a particularly convenient choice of thin-part coordinates coming from the \textit{principal boundary} constructed by Eskin-Masur-Zorich \cite{EskMasZor}; these coordinates are detailed in Section \ref{sec:prodcoords}. The construction of nonergodic trajectories is performed in Section \ref{sec:induction} by an inductive procedure. In Section \ref{sec:concluding} we prove Theorem \ref{thm:NE} alongside its corollaries, subject to some technical assumptions which are removed in Sections \ref{sec:components} and \ref{sec:absstrata}. 

In Section \ref{sec:IET}, we establish consequences for interval exchange transformations. Appendix \ref{sec:exceptional} considers non-generic surfaces.

\subsection{Notation}

We write $A \lesssim B$ or $A = O(B)$ if $A \le CB$ for some constant $C > 0$, and $A \asymp B$ if $A \lesssim B \lesssim A$. We write $A \ll B$ if $A \le cB$ for some constant $c > 0$ which is assumed to be sufficiently small. The notation $A \sim B$ means $A/B \to 1$. For auxiliary parameters $par$, we use subscripts in asymptotic notation to denote dependency; for example $A \lesssim_{par} B$ if $A \le C_{par} B$ for some $C_{par} > 0$ depending on $par$. We always allow constants to depend on the genus. The letter $C$ denotes an implicit constant whose value may change from line to line. We will frequently identify $\C = \R^2$.

\subsection{Acknowledgments} Research partially funded by NSF RTG grant No. DMS-2230900. I would like to thank my advisor Paul Apisa for suggesting this problem and providing the proof of Lemma \ref{lemma:arithmeticconverse}. I would also like to thank Polina Baron, Jon Chaika, Howard Masur, and Elizaveta Shuvaeva for helpful discussions.

\subsection{AI Disclosure}

The following portions of the proof of Theorem \ref{thm:NE} were developed and refined with AI assistance. Early versions of Lemma \ref{lemma:transfermeasest} and Proposition \ref{prop:seeds} were found in conversation with ChatGPT 6 Astra. Additionally, the shrinking targets in a first draft only proved the dimension bound for \textit{divergent} trajectories, and only worked in positive rel; ChatGPT was used to help locate the improved targets of this paper and to extend to the absolute case. Figures were hand-drawn and then converted to TikZ using Codex, and ChatGPT was used for routine literature searching and proofreading. All writing is human-generated.

\section{Background and preliminary results}\label{sec:background}

In this section, we discuss briefly the necessary background knowledge on translation surfaces, and take the opportunity to set notation. For additional background material, we refer the reader to the standard references \cite{Wri}, \cite{AthMas}.

\subsection{Translation surfaces}

A \textit{translation surface} is a pair $X = (M,\omega)$, where $M$ is a (compact, connected) Riemann surface, and $\omega$ is a (nonzero) holomorphic 1-form on $M$; throughout, we assume $M$ is of genus $g \ge 2$. Let $\Sigma$ denote the zero set of $\omega$; then $\Sigma$ is nonempty, and the orders of zeros in $\Sigma$ form a partition of $2g-2$. Away from $\Sigma$, one can choose local coordinates where $\omega = \dz$. This endows $X$ with a conical flat metric.

Let $\Mc_g$ denote the moduli space of genus $g$ Riemann surfaces. Then the \textit{Hodge bundle} $\Omega \Mc_g$ of holomorphic 1-forms over $\Mc_g$ (with its zero section removed) admits a natural stratification
\begin{equation*}
    \Omega \Mc_g = \bigcup_{\kappa \vdash 2g-2} \Hc(\kappa),
\end{equation*}
where $\Hc(\kappa)$ is the set of holomorphic 1-forms whose zero multiplicities are of type $\kappa$. The \textit{area} of a translation surface $X$ is $\Area(X) = \frac{i}{2}\int_M \omega \wedge \Bar{\omega}$; the unit-area locus $\Omega^1\Mc_g \subseteq \Omega\Mc_g$ consists of surfaces $X$ with $\Area(X) = 1$, and we write $\Hc^1(\kappa) = \Hc(\kappa) \cap \Omega^1\Mc_g$.

A stratum $\Hc(\kappa)$ is \textit{absolute} if $\kappa = (2g-2)$ and so all surfaces $X \in \Hc(\kappa)$ have a single cone point with multiplicity $2g-2$, or equivalently if $H_1(M,\Sigma;\Z) = H_1(M;\Z)$. If a stratum is not absolute, we say it has \textit{positive rel}.

A \textit{saddle connection} on a translation surface $X$ is a flat geodesic $\gamma$ joining two cone points of $\omega$, without any singular points along its interior. We let $\SC_X$ denote the set of all saddle connections on $X$. The \textit{holonomy} of a saddle connection $\gamma \in \SC_X$ is given by $\hol_X(\gamma) = \int_\gamma \omega$, and its \textit{length} by $|\gamma|_X = |\hol_X(\gamma)|$. When the underlying surface $X$ is understood, we will often omit it from the notation. The \textit{systole} $\sys(X)$ of a translation surface $X$ is the length of its shortest saddle connection.

\subsection{Connected components of strata}

Most strata are connected, but a stratum may have as many as three connected components, depending on hyperellipticity and the parity of a spin structure. These components were classified by Kontsevich-Zorich in \cite{KonZor}.

A Riemann surface $M$ is \textit{hyperelliptic} if there exists an involution $\tau \in \Aut(M)$ with $M/\gen{\tau} \cong \P_\C^1$. A component $\Cc \subseteq \Hc(\kappa)$ is hyperelliptic if every $X \in \Cc$ has hyperelliptic underlying Riemann surface. By a dimension count, hyperelliptic components can only exist in $\Hc(2g-2)$ and $\Hc(g-1,g-1)$.

To define the spin structure on a flat surface $X = (M,\omega)$, let $\wind(\gamma) \in \Z$ be the winding number of a curve $\gamma$ in $X$. Choose a symplectic basis $\{\alpha_1,\beta_1,...,\alpha_g,\beta_g\}$ for $H_1(M;\Z)$ avoiding $\Sigma$, and set
\begin{equation*}
    \phi(X) = \sum_{i=1}^g (\wind(\alpha_i)+1)(\wind(\beta_i) + 1) \quad \mod{2}.
\end{equation*}
When $\omega$ has only even-order singularities, the parity $\phi(X) \in \Zmod{2}$ is well-defined independent of the choice of basis. We say $X$ has \textit{even spin structure} if $\phi(X) = 0 \mod{2}$, and \textit{odd spin structure} if $\phi(X) = 1 \mod{2}$. This parity is invariant under continuous deformations, and therefore is constant along any connected component.

\begin{thm}[\cite{KonZor}, Theorems 1,2]\label{thm:KonZor}
    All connected components of a stratum of abelian differentials are described by the following list.
    \begin{itemize}[label=$-$]
        \item If $g = 2$, then $\Hc(2)$ and $\Hc(1,1)$ are connected and hyperelliptic.
        \item If $g = 3$, then $\Hc(4)$ has two components, being $\Hc_{\hyp}(4)$ and $\Hc_{\odd}(4)$. Similarly, $\Hc(2,2)$ has two components $\Hc_{\hyp}(2,2)$ and $\Hc_{\odd}(2,2)$.
        \item If $g \ge 4$, then $\Hc(2g-2)$ consists of three components, being $\Hc_{\hyp}(2g-2)$, $\Hc_{\even}(2g-2)$, and $\Hc_{\odd}(2g-2)$.
        \item If $g \ge 5$ is odd, then $\Hc(g-1,g-1)$ has three components, being $\Hc_{\hyp}(g-1,g-1)$, $\Hc_{\even}(g-1,g-1)$, and $\Hc_{\odd}(g-1,g-1)$.
        \item If $g \ge 4$ is even, then $\Hc(g-1,g-1)$ has two components, being $\Hc_{\hyp}(g-1,g-1)$ and $\Hc_{\nonhyp}(g-1,g-1)$.
        \item If $\kappa = (2l_1,...,2l_n)$ is not of any of the previous forms, then $\Hc(\kappa)$ has two components, being $\Hc_{\even}(\kappa)$ and $\Hc_{\odd}(\kappa)$.
        \item All other strata are connected.
    \end{itemize}
\end{thm}

\begin{rmk}
    As stated, Theorem \ref{thm:KonZor} applies only to \textit{positive} integer partitions, i.e., strata without additional marked points, whereas it will be useful for us to consider nonnegative integer partitions when degenerating to the boundary. However, it is easy to see that the number and classification of connected components depend only on the positive part of a nonnegative partition.
\end{rmk}

\subsection{Period coordinates}

Choose a surface $X_0 = (M_0,\omega_0) \in \Hc(\kappa)$, and let $\gamma_1,...,\gamma_{d}$ be a $\Z$-basis for relative homology $H_1(M_0,\Sigma_0;\Z)$, with $d = 2g+|\kappa| - 1$. Define $\Phi \colon \Hc(\kappa) \to \C^d$ by
\begin{equation*}
    \Phi(M,\omega) = \biggl( \int_{\gamma_i} \omega \biggr)_{i=1}^d.
\end{equation*}
The maps $\Phi$ form an atlas of $\C$-linear charts on $\Hc(\kappa)$, and give each stratum the structure of a $\C$-linear orbifold.

On each component $\Cc \subseteq \Hc(\kappa)$, there is a natural smooth volume form $\Vol_\Cc$ given by pulling back the Lebesgue measure on $\C^d$ in period coordinates. This measure is easily seen to be infinite (consider the action of $\C^\times$ on $\Hc(\kappa)$), but it is a remarkable result due independently to Masur \cite{Mas1} and Veech \cite{Vee1} that, if one considers instead the measure $\mu_{\Cc^1}$ given by \textit{coning}:
\begin{equation*}
    \mu_{\Cc^1}(B) = \Vol_{\Cc}(\{tX : t \in [0,1],\, X \in B \}),
\end{equation*}
then $\mu_{\Cc^1}$ is a finite measure.

The group $\SL_2(\R)$ acts naturally on $\C = \R^2$, and therefore on $\Omega \Mc_g$ in period coordinates. This action preserves the stratification as well as the unit-area locus; moreover, this action is ergodic and measure-preserving with respect to the Masur-Veech measures $\mu_{\Cc^1}$. We will be particularly interested in the one-parameter subgroups $\{g^t\}_{t \in \R}$, $\{u_s\}_{s \in \R}$, and $\{r_\theta\}_{\theta \in \S^1}$ defined by
\begin{equation*}
    g^t = \begin{bmatrix}
        e^{-t} & 0 \\
        0 & e^{t}
    \end{bmatrix}, \quad \quad u_s = \begin{bmatrix}
        1 & 0 \\
        s & 1
    \end{bmatrix}, \quad \quad r_\theta = \begin{bmatrix}
        \cos \theta & \sin \theta \\
        -\sin \theta & \cos \theta
    \end{bmatrix}.
\end{equation*}
The subgroup $\{g^t\}_{t \in \R}$ corresponds to the \textit{Teichm\"uller geodesic flow}, and the subgroup $\{u_s\}_{s \in \R}$ to the (vertical) \textit{horocycle flow}.

\subsection{Dehn twists}

Suppose $S = S_{g,n}$ is an oriented topological surface of genus $g$ with $n$ marked points $\Sigma$, and let $A \subseteq S \setminus \Sigma$ be an embedded annulus. Given an arc $\alpha$ on $S$, we define its \textit{Dehn twist} $T_A\alpha$ about $A$ to be the arc obtained by twisting $\alpha \cap A$ a full turn around the annulus, and acting by the identity elsewhere. If $\gamma$ is a core running once around the center of $A$, then we have $T_A\alpha = \alpha + i(\alpha,\gamma)\gamma$ in $H_1(S,\Sigma;\Z)$, with $i(\alpha,\gamma)$ the algebraic intersection number of $\alpha,\gamma$. We will make use of the following elementary observation.

\begin{lemma}\label{lemma:Dtwisttrivial}
    $T_A$ preserves topological types of arcs. In particular, if $\sfrak$ is some collection of interiorly disjoint arcs so that cutting $S$ along $\sfrak$ decomposes the surface into subsurfaces $F_1,...,F_r$, then cutting $S$ along $T_A\sfrak$ produces a decomposition of the same type.
\end{lemma}

\subsection{Nonergodicity, divergence, and minimality}

For each direction $\theta \in \S^1$, the flat translation structure on $X \in \Omega\Mc_g$ induces a singular flow $(\varphi_\theta^t)_{t \in \R}$ by moving in straight lines in direction $\theta$. This flow is \textit{minimal} if every $\varphi_\theta^t$-orbit is dense. Let $\NM(X) \subseteq \S^1$ be the set of directions for which the flow $\varphi_\theta^t$ is non-minimal; it is well-known that $\NM(X) \subseteq \{\arg \hol_X(\gamma) : \gamma \in \SC_X\}$, and in particular $\NM(X)$ is countable.

Note that the area form $\Area = \frac{i}{2}\omega \wedge \Bar{\omega}$ on $X$ is preserved by $\varphi_\theta^t$; we say $\theta$ is an \textit{ergodic direction} if $\Area$ is $\varphi_\theta^t$-ergodic. We will make use of the following well-known criterion for showing that a direction $\theta \in \S^1$ is not ergodic.

\begin{prop}\label{prop:NUEcriterion}
    Suppose $X \in \Omega\Mc_g$, and $(T_n)_n$ are subsurfaces of $X$ with geodesic boundary so that for some $\theta \in \S^1$, we have:
    \begin{enumerate}[label=(\alph*)]
        \item $\frac{1}{4}\Area(X) < \Area(T_n) < \frac{3}{4}\Area(X)$ for all $n \ge 0$;
        \item $\sum_{n \ge 0} \Area(T_n \Delta T_{n+1}) < \infty$, and;
        \item $\sum_{\sigma \subseteq \del T_n} |\hol_{X}(\sigma) \wedge e^{i\theta}| \to 0$ as $n \to \infty$.
    \end{enumerate}
    Then $\varphi_\theta^t$ is not ergodic with respect to area, and $\theta \in \NE(X)$.
\end{prop}
\begin{proof}
    This follows verbatim from the proof of \cite[Theorem~2.1]{MasSmi} (which is stated when the subsurfaces are cylinders or cylinder complements). The exact statement above is recorded in \cite[Theorem~4.3.2]{AthMas}.
\end{proof}

Note that, if $\Area$ is not ergodic, then the flow $\varphi_\theta^t$ will never be uniquely ergodic. Therefore $\NE(X) \subseteq \NUE(X)$ (the reverse inclusion is not true: see \cite{ChaMasWol}).

A direction $\theta \in \S^1$ is said to be \textit{recurrent} on $X$ if there is a compact subset $K \subseteq \Mc_g$ so that, if $g^tr_\theta X = (M_\theta^t,\omega_\theta^t)$, then there are arbitrarily large times $t > 0$ for which $M_\theta^t \in K$. Otherwise, $\theta$ is said to be \textit{divergent}. We let $\Div(X) \subseteq \S^1$ be the set of all divergent directions on $X$. \textit{Masur's criterion} relates $\NE(X)$ to $\Div(X)$.

\begin{thm}[\cite{Mas}, Theorem 1.1]\label{thm:Mascriterion}
    Suppose $\theta \in \S^1$ is such that $\varphi_\theta^t$ is minimal but not uniquely ergodic. Then $\{g^tr_\theta X\}_{t>0}$ projects to a divergent trajectory in moduli space. In particular, we have
    \begin{equation*}
        \NE(X) \subseteq \NUE(X) \subseteq \Div(X) \cup \NM(X),
    \end{equation*}
    and so $\dim_H \NE(X) \le \dim_H \NUE(X) \le \dim_H \Div(X)$.
\end{thm}

\begin{rmk}
    \cite{Mas} works with the vertical foliation on $X$ and (in our convention) the reversed geodesic flow $g^{-t}$. These two statements are equivalent, since $g^t = r_{-\pi/2}\cdot g^{-t}\cdot r_{\pi/2}$.
\end{rmk}

\section{An outline of the proof}\label{sec:outline}

In this section, we provide an outline of the proof of Theorem \ref{thm:NE}, subject to some technical assumptions which will be removed in later sections.

\subsection{Assumptions and conventions}

In this section, we put in place some assumptions that hold true for a ``typical'' stratum $\Hc(\kappa)$; this will give all of the main ideas of the proof (in the positive-rel case), while removing some bookkeeping. In Sections \ref{sec:prodcoords}-\ref{sec:concluding}, we make the following assumptions:
\begin{enumerate}[label=(\textbf{\Alph*})]
    \item \label{assm:reldefs} $\Hc(\kappa)$ has rel deformations. This excludes $\kappa = (2g-2)$.
    \item \label{assm:connected} $\Hc(\kappa)$ is connected. This excludes $\kappa$ of the form $(2g-2)$ or $(g-1,g-1)$ for $g \ge 3$, or $(2l_1,...,2l_n)$.
    \item \label{assm:boundaryconnected} Set $\kappa' = (k_1+k_2-2,k_3,...,k_n)$, perhaps up to reordering $\kappa$. Then $\Hc(\kappa')$ is also connected.
\end{enumerate}

Assumptions \ref{assm:connected} and \ref{assm:boundaryconnected} are straightforward to remove (when $\kappa \ne (2,2)$), and essentially amount to realizing certain configurations of boundary degenerations in various connected components; we will describe how to do this in Section \ref{sec:components}. Removing Assumption \ref{assm:reldefs} is much more involved, and requires modifying the shrinking target regions. This will be done in Section \ref{sec:absstrata}.

\begin{rmk}
    Assumption \ref{assm:boundaryconnected} implies Assumption \ref{assm:connected}, except in a single case. Indeed, suppose $\Hc(\kappa) \to \Hc(\kappa')$ with $\Hc(\kappa)$ disconnected. Then either $\kappa = (2l-1,2l-1)$ or $\kappa$ has even entries. If $\kappa = (2l-1,2l-1)$, then $\kappa' = (4l-4)$, and so either $l = 1$, in which case $\Hc(0)$ and $\Hc(1,1)$ are both connected, or $l > 1$ and $\Hc(\kappa')$ has multiple components. If $\kappa$ has even entries, then $\kappa'$ also has even (nonzero) entries, hence $\Hc(\kappa')$ is disconnected unless $\kappa' = (2)$. This in turn implies $\Hc(\kappa) = \Hc(2,2)$. The converse implication is obviously false: take for example $\Hc(5,3) \to \Hc(6)$.
\end{rmk}

\begin{conv}\label{conv:prong}
    We will always assume that the cone points of a translation surface $X$ are marked, so that there is a coherent choice of cone point of a certain order. Whenever possible, we will also suppress \textit{prongs} and \textit{prong matchings}, defined in Section \ref{subsec:openingclosing}. Since this data is discrete and does not affect our arguments, there is no harm in doing so. Alternatively, one may first consider only the case where $\kappa = (1,1,k_3,...,k_n)$ and the first multiplicity-1 zero is marked.
\end{conv}

\begin{conv}\label{conv:parallel}
    Working measurably, we assume all surfaces $X \in \Hc(\kappa)$ have \textit{no accidental parallelisms}: any two non-homologous saddle connections have non-parallel holonomy vectors. This is a full-measure $\SL_2(\R)$-invariant condition in strata, but will never hold in a proper affine subvariety.
\end{conv}

\subsection{Outline of the argument} 
By Masur's criterion \cite[Theorem 1.1]{Mas}, any minimal nonergodic direction $\theta$ will be such that $\{g^tr_\theta X\}_{t > 0}$ diverges in $\Hc(\kappa)$ (although the converse is not true; see e.g. \cite{CheMas1}). In this section, we provide a sketch of the proof that the set of \textit{divergent trajectories} is a.e. dimension $\frac{1}{2}$; promoting this to nonergodicity comes from more careful consideration of the appropriate boundary regions. The proof strategy of Theorem \ref{thm:NE} was inspired by work of Apisa-Masur \cite{ApiMas} on lower bounds for the dimension of divergent-on-average trajectories.

We begin with a heuristic. Choose a surface $\Bar{X} \in \del \Hc^1(\kappa)$ lying in the \textit{boundary} of $\Hc(\kappa)$ (for some suitable choice of boundary), obtained by degenerating a single saddle connection. Then an $h$-neighborhood of $\Bar{X}$ in the $\epsilon$-thin part will look like a product
\begin{equation*}
    B_{h}^{\del \Hc^1(\kappa)}(\Bar{X}) \times B_\epsilon^\C(0).
\end{equation*}
In particular, a surface $X$ in this ball will have bounded geometry away from the $\epsilon$-short saddle connection, and so one can hope $X$ has $\gtrsim R^2$ saddle connections of length $R$ which are $\gtrsim R^{-2}$-separated, for some large-but-not-too-large $R$. Applying geodesic flow in a small sector around each such saddle connection lands in the $\epsilon'$-thin part for some $0 < \epsilon' < \epsilon$; assuming all events were independent, we would expect the number of times this process lands $h$-close to $\Bar{X}$ to be approximately the ratio of volumes
\begin{equation}\label{eq:heuristic}
    \frac{\mu_{\Hc^1(\kappa)}(B_{h}^{\del \Hc^1(\kappa)}(\Bar{X}) \times B_{\epsilon'}^\C(0))}{\mu_{\Hc^1(\kappa)}(\{X : \sys(X) < \epsilon'\})}R^2 \gtrsim_{\Bar{X}}h^{O(1)} R^2,
\end{equation}
with the implicit constant not depending on $\epsilon,\epsilon'$. Iterating this process indefinitely would yield a $\frac{1}{2}$-dimensional set of divergent trajectories.

There are two major difficulties in making this proof sketch rigorous. The first bottleneck happens in the base case, where \eqref{eq:heuristic} needs to be justified. For $R \gg_{\Bar{X},h,\epsilon,\epsilon'} 1$ this estimate holds as a consequence of ergodicity of the $\SL_2(\R)$-action on $\Hc^1$, but to obtain divergence as opposed to just divergence on average, we must ensure the trajectories obtained in this way never drop down into the thick part, which requires quantitative restrictions on the size of $R$. To treat this first difficulty, we start by choosing coordinates near the boundary which give ``thick-part'' geometry away from a single short homology class. These coordinates are supplied by the \textit{principal boundary} constructed by Eskin-Masur-Zorich \cite{EskMasZor}. From there, we use \textit{spectral gap} of the $\SL_2(\R)$-action on the boundary to obtain the required quantitative upper bounds on $R$; the existence of this spectral gap was established by Avila-Gou\"ezel-Yoccoz \cite{AviGouYoc}. It will be more convenient to work instead with the horocycle flow, where polynomial decay of correlations was established by Nevo-R\"uhr-Weiss \cite{NevRuhWei} as a consequence of the existence of spectral gap.

A second difficulty appears when one tries to iterate this argument. At the $(n+1)$-st iteration, we must condition not only on being in the thin part but rather the portion of the thin part which is in the image of the $n$-th iteration. To deal with this, we prove a \textit{transference bound} \eqref{eq:transfermeasest}, which provides exactly this control. Throughout, it will be important that $R$ is of exponential size in $h^{-1}$, so that polynomial losses in $h$ can always be absorbed in the final dimension computation. Promoting from divergence to nonergodicity then follows from slightly more careful bookkeeping. Once all of this has been arranged, the strategy of proof is as follows.
\begin{enumerate}
    \item Fix sequences $(h_n)_n$ tending to zero and $(R_n)_n$ tending to infinity.
    \item Locate a suitable family $(\Bc_{h_n})_n$ of shrinking targets in the $h_n$-thin part of moduli space, close to a face of the principal boundary of the form $\Hc^1(0) \times \Hc^1(\kappa')$ obtained by pinching off a torus. Surfaces in $\Bc_{h_n}$ will be close to axis-aligned $h_n \times h_n^{-1}$ rectangles in developing coordinates, glued along an $h_n$-short slit $\sfrak$.
    \item Choose a root surface $X_0$ with a vertical saddle connection $\sfrak$, and apply a long horocycle flow $u_sX_0$ with $s \in [R_0,2R_0] \cap \Z$. Keep each $s$ for which $u_sX_0 \in \Bc_{h_0}$. By our choice of dimensions of surfaces in $\Bc_{h_0}$, we can locate on $u_sX_0$ an $h_0 \times h_0$ annulus; Dehn twisting $\sfrak$ about this annulus produces a new saddle connection $\sfrak'$ making definite angle with $\sfrak$. Act by $\SL_2(\R)$ so that $\sfrak'$ is vertical of length $h_1$, and continue the process. The assumption $s \in \Z$ ensures that angles of distinct Dehn twists are $R_0^{-2}$-separated, and decay of correlations for the horocycle flows implies that $\mu_{\Hc^1(\kappa)}(\Bc_{h_0})R_0\gtrsim h_0^{O(1)}R_0$ children are produced this way (Proposition \ref{prop:effcounting}).
    \item In general, if $X_n$ is a generation-$n$ surface, we repeat Step (3) with $h_0 \to h_n$, $R_0 \to R_n$. To ensure that this process does not terminate, we show that the generation-$(n+1)$ conditional measure can be controlled by the generation-$n$ conditional (Lemma \ref{lemma:transfermeasest}), which by induction allows us to find a large set of roots $X_0$ for which this process continues indefinitely (Proposition \ref{prop:seeds}).
    \item By putting small intervals around the directions of each child and pulling them back to $X_0$, we obtain a Cantor set $\Theta \subseteq \S^1$. Since each generation yields $h_n^{O(n)} R_n$ children whose angles are $\gtrsim h_n^{O(n)} R_n^{-2}$-separated, it follows that $\dim_H\Theta = \frac{1}{2}$. Moreover, enforcing a summability criterion $\sum_nh_n^2 < \infty$ forces any direction $\theta \in \Theta$ to have non-ergodic translation flow on $X_0$.
\end{enumerate}

\begin{figure}[H]
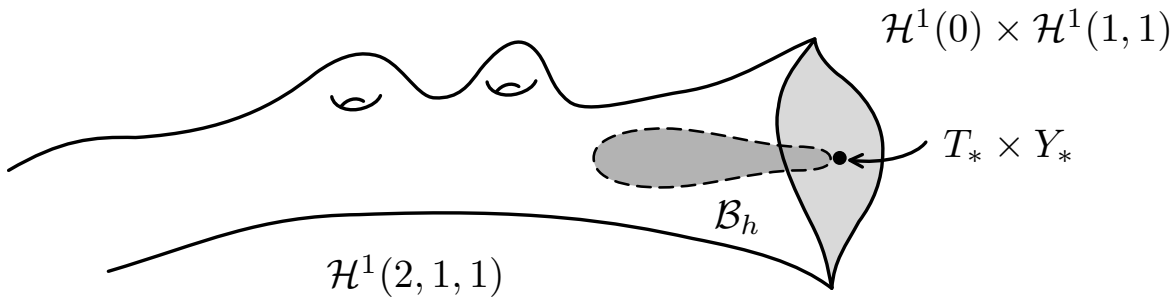

    \centering
    \BirdFig{0.75}
    \caption{A schematic of the thin-part decomposition used in the proof for $\Hc(2,1,1)$}
    \label{fig:Bird}
\end{figure}

\subsection{Order of quantifiers}

Throughout, we will have various parameters $Y_*,\epsilon_0,C_0,K$, as well as scales $h_n,R_n$. The surface $Y_*$ will be a model surface around which we build our boundary degenerations, the constant $\epsilon_0$ will be the radius of a ball near the boundary, $C_0$ will be the length of the rescaled arcs in the construction of $\Theta$, and $K$ will be a large parameter used to define $h_n,R_n$, sufficiently large to beat out all earlier implicit constants in the proofs. The order in which we choose parameters is then: first choose $Y_*$, then $\epsilon_0$, then $C_0$, then $K$. From there, take
\begin{equation*}
    h_n = \frac{1}{n+K}, \quad \quad R_n = \exp((n+K)^2).
\end{equation*}
The scales $h_n,R_n$ are chosen in this way so as to satisfy the following properties:
\begin{enumerate}[label=(\alph*)]
    \item $\frac{1}{2}h_n < h_{n+1} < h_n$;
    \item $\sum_n h_n^2 < \infty$;
    \item $\log R_n =o( \log (R_0\cdots R_{n-1}))$;
    \item $(h_0\cdots h_n)^{-O(1)} =o( R_n)$.
\end{enumerate}

\section{Product coordinates on strata}\label{sec:prodcoords}

We now begin the proof of Theorem \ref{thm:NE} under Assumptions \ref{assm:reldefs}, \ref{assm:connected}, and \ref{assm:boundaryconnected}.

To start, we describe convenient coordinates near the boundary of moduli space. This will allow us to locate the boundary surface $\Bar{X} = T_* \cup Y_*$ as in the outline. We will require two types of surgeries on holomorphic one-forms, being \textit{opening and closing zeros}, and \textit{connect sums}. For background on both operations, see \cite{EskMasZor} and Winsor \cite{Win}; for the genus-2 case see McMullen \cite{McM}.

\subsection{Opening and closing zeros}\label{subsec:openingclosing}

Suppose $\kappa' = (p+q-2,k_3,...,k_n)$ is a partition of $2g-4$, and let $Y \in \Hc(\kappa')$ have distinguished zero $O$ of order $p+q-2$. The process of \textit{opening a zero} involves breaking up this cone point into two zeros $P,Q$ of orders $p-1,q-1$ respectively, yielding a new surface $\Tilde{Y} \in \Hc(p-1,q-1,k_3,...,k_n)$; the reverse operation is referred to as \textit{closing a zero}.

To start, choose a vector $z \in \C^\times$. By acting by $\SO(2)$, we may assume $z = ih$ is upwards vertical. On $Y$, there are exactly $m = p+q-1$ vertical \textit{prongs} $\eta$ emanating from $O$. Assume that for each such prong, the closed vertical segment of length $h$ does not hit any zeros of $\omega$. Order the prongs $\{\eta_k\}_{k=1}^m$ in counterclockwise cyclic order, for some distinguished choice of $\eta_1$. Cut the first $q$ prongs $\eta_1,...,\eta_q$ along these vertical arcs, and reglue the left side of the $i$-th slit to the right side of the $(i+1)$-st slit, with entries taken cyclically. This process produces a surface $\Tilde{Y} \in \Hc(p-1,q-1,k_3,...,k_n)$, and is known as \textit{opening a zero}. Note that this process is entirely local.

Conversely, one can \textit{close} a pair of zeros $P,Q \in \Tilde{Y}$ of orders $p-1,q-1$ to a single zero $O$ on $Y$ of order $p+q-2$. Suppose $\gamma \colon P \to Q$ is a distinguished vertical saddle connection. Since $Q$ has order $q-1$, there are exactly $q$ downward-facing prongs at $Q$; we assume that the remaining downwards vertical segments emanating from $Q$ of the same length as $\gamma$ hit no cone points. Cut along these slits. Wrapping counterclockwise around $Q$ connects each slit to another through a $2\pi$-angle sector; if we reglue these slits through this matching, the point $Q$ becomes regular, whereas $P$ picks up an additional cone angle of $2\pi (q-1)$, recovering our original surface $Y$. This process is called \textit{closing a zero}, and once again is completely local. The operations of opening and closing zeros are each other's inverses, up to the finite data hidden in Convention \ref{conv:prong}.

\subsection{Torus splittings}\label{subsec:torussplitting}

Suppose $Y \in \Hc(p+q-2,k_3,...,k_n)$, and $T \in \Hc(0)$ is a torus. Given a particular vertical prong on $Y$ emanating from the cone point $O$ of order $p+q-2$, we may produce a \textit{slit construction} $X \in \Hc(p,q,k_3,...,k_n)$ as follows. Open the zero $O$ on $Y$ to obtain a saddle connection connecting cone points $P,Q \in Y$ of orders $p-1,q-1$ respectively. Now, cut along this saddle connection to obtain two vertical homologous slits $\sfrak = \{\sigma^+,\sigma^-\}$. Cut slits of identical height emanating from the origin on the torus $T$, and reglue the pairs of slits in the non-trivial way to form a connected translation surface $X = T \#_\sfrak Y$. It is straightforward to verify that $X \in \Hc(p,q,k_3,...,k_n)$.

\begin{rmk}
    The surface $X = T\#_\sfrak Y$ is not (directly) a connect sum, but rather a two-step process: first open a zero at $Y$ and then perform a connect sum with a torus $T$. Importantly, $Y$ is not a subsurface of $X$ up to measure zero, whereas $T$ will be.
\end{rmk}

\begin{figure}[H]
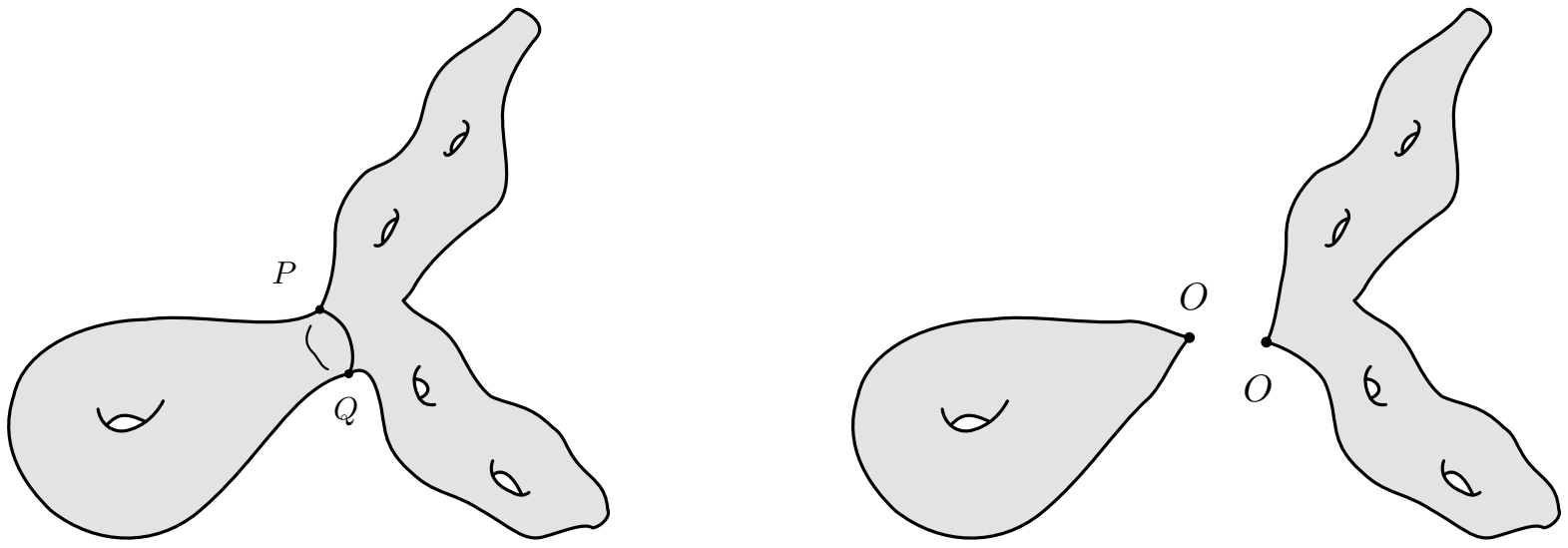

    \centering
    \TorusSplitFig{0.6}
    \caption{A connect sum in $\Mc_5$ with boundary degeneration in $\Mc_{1,1} \times \Mc_{4,1}$}
    \label{fig:TorusSplit}
\end{figure}

Given a translation surface $X$, a \textit{torus splitting} over $X$ is a pair $\sfrak = \{\sigma^+,\sigma^-\}$ of homologous saddle connections on $X$ so that cutting $X$ along these saddle connections produces two components $T^\circ,Y^\circ \subseteq X$, with $T^\circ$ being a slit torus. We let
\begin{equation*}
    \hol_X(\sfrak) = \hol_X(\sigma^+) = \hol_X(\sigma^-)
\end{equation*}
be the holonomy of the slits. A torus splitting $(X,\sfrak)$ is of \textit{type $(p,q)$} if $\del \sigma^\pm = Q-P$, where $P,Q \in \Sigma$ are zeros with $\ord_X(P) = p$, $\ord_X(Q) = q$. We moreover say a splitting $\sfrak$ is \textit{multiplicity two} if $\sfrak$ is the full set of all saddle connections in a homology class. We let
\begin{equation*}
    \widehat{\Hc}_{(p,q)}^1(\kappa) =\left\{ (X,\sfrak) : X \in \Hc^1(\kappa),\ \text{$\sfrak$ is a multiplicity-two $(p,q)$-torus splitting over $X$} \right\}.
\end{equation*}
For notational convenience, we fix from now on a type $(p,q)$ and write $\splittings = \widehat{\Hc}_{(p,q)}^1(\kappa)$. If $\kappa = (1,1)$, we mark one of the tori in the splitting.

\begin{lemma}\label{lemma:torussplittingcover}
    The forgetful map $\splittings \to \Hc^1(\kappa)$ is a local isomorphism in period coordinates with open, dense, full measure image. The fibers of this map are discrete.
\end{lemma}
\begin{proof}
    It is clear that admitting a multiplicity two $(p,q)$-torus splitting is an open $\SL_2(\R)$-invariant condition. Therefore, if Assumption \ref{assm:connected} holds, then ergodicity of the $\SL_2(\R)$-action, alongside the fact that the Masur-Veech measure is fully supported, implies that this set is open, dense, and full measure so long as it is nonempty.

    We claim that a torus splitting $(X,\sfrak) \in \splittings$ exists, which completes the first portion of the proof. Indeed, such a surface can be easily constructed by choosing a surface $Y \in \Hc^1(\kappa')$, opening the zero of order $p+q-2$, cutting a slit along the distinguished vertical prong, cutting an identical slit on a torus, and regluing opposite sides.

    To see discreteness of the fibers, note they are a subset of $H_1(M,\Sigma;\Z)$.
\end{proof}

For a $\mu_{\Hc^1(\kappa)}$-generic surface, the size of the fiber in Lemma \ref{lemma:torussplittingcover} is countable.  Indeed, the map which takes $X \in \Hc^1(\kappa)$ and returns the cardinality of its fiber is measurable and $\SL_2(\R)$-invariant, hence a.e. constant. Thus, it suffices to show that for any finite $N$, there exists a positive-measure set of surfaces in $\Hc^1(\kappa)$ whose fiber size is at least $N$; a set of surfaces of this form is constructed in Lemma \ref{lemma:dehntwists}. Alternatively, one can use the positivity of Siegel-Veech constants of \cite{EskMasZor}

\begin{figure}[H]
    \centering
    \ConnectSumFig{0.8}
    \caption{A torus splitting in $\Hc(2,1,1)$}
    \label{fig:ConnectSum}
\end{figure}

We let $\widehat{\mu}$ denote the Lebesgue measure on $\splittings$ given by pulling back Masur-Veech measure $\mu_{\Hc^1(\kappa)}$ under the forgetful map, putting discrete measure on the fibers.

\subsection{The splitting map}

We define a \textit{splitting map}
\begin{equation*}
    \Phi \colon \splittings \to \C \times [0,1] \times \Hc^1(0) \times \Hc^1(\kappa')
\end{equation*}
given by
\begin{equation*}
    \Phi(X,\sfrak) = \bigl( \hol_X(\sfrak), \Area(T^\circ), T,Y \bigr),
\end{equation*}
where $T,Y$ are obtained from $T^\circ,Y^\circ$ respectively as follows. On $T^\circ$, fill back in the slit to obtain a marked torus, forget the additional marked point, and then rescale to unit area. For $Y^\circ$, close the zero associated to the slit $\sfrak \colon P \to Q$ and rescale to unit area to yield $Y$.

\begin{thm}\label{thm:Phiisomorphism}
    The map $\Phi$ is, up to null sets, a global uniformly finite-to-one map commuting with the product $\SL_2(\R)$-action (where $\SL_2(\R)$ acts trivially on the area factor $[0,1]$). Moreover, the pushforward of $\widehat{\mu}$ by $\Phi$ is given in product coordinates a.e., up to normalization, by
    \begin{equation*}
        \Phi_*\widehat{\mu} = d^2z\bigl(a(1-a)^{d-4} \da\dmu_{\Hc^1(0)}\dmu_{\Hc^1(\kappa')}\bigr).
    \end{equation*}
    The fibers of $\Phi$ are a.e. uniformly finite, and correspond to the choices of data in Convention \ref{conv:prong}.
\end{thm}
\begin{proof}
    The local version of this statement is proven in \cite[Lemma 9.8]{EskMasZor}. To promote to the global statement, note that the map $\Phi$ is indeed measurably uniformly finite-to-one, since opening and closing zeros is a reversible process, up to finite data. Choose a torus splitting $(X,\sfrak)$ and apply geodesic flow to the surface in the direction of the slit; by Convention \ref{conv:parallel}, for sufficiently large times the slit will be the systole and much shorter than all other saddle connections. This will allow us to apply the local computation; after geodesic flow the coordinate map is locally volume-preserving by \cite[Lemma 9.8]{EskMasZor}, and so pulling back and using $\SL_2(\R)$-equivariance supplies the local formula at $(X,\sfrak)$. Taking a countable cover of these coordinate charts finishes the global proof. Moreover, the size of the fibers of $\Phi$ is a.e. constant: for a given tuple $(z,a,T,Y)$ without accidental parallelisms, one can again apply geodesic flow in the direction of $z$ until the slit is much shorter than all other vectors; the fiber of $\Phi$ at this point will consist of the possible prong matchings, which has constant finite cardinality.
\end{proof}

\begin{rmk}
    In genus $2$, Theorem \ref{thm:Phiisomorphism} is due to McMullen \cite[Section 11]{McM}.
\end{rmk}

\begin{conv}\label{conv:productidentification}
    In view of Theorem \ref{thm:Phiisomorphism}, we will oftentimes identify $\splittings$ with its image under $\Phi$, suppressing the combinatorial data of Convention \ref{conv:prong}. More precisely, sets defined in product coordinates should be understood as their preimages under $\Phi$, and product measures are implicitly tensored with normalized counting measure on the fibers. Each geometric construction and estimate will hold uniformly for all such choices, and so there will be no harm in this abuse of notation.
\end{conv}

Given $z \in \C$ and $I \subseteq [0,1]$ an interval, let us consider the \textit{slice} $\splittings_{z,I} \subseteq \splittings$, defined locally in product coordinates by
\begin{equation*}
    \splittings_{z,I} = \{z\} \times I \times \Hc^1(0) \times \Hc^1(\kappa').
\end{equation*}
We define a conditional measure $\nu_{z,I}$ on $\splittings_{z,I}$ by
\begin{equation*}
    \dnu_{z,I} = C\cdot a(1-a)^{d-4}\da|_I\dmu_{\Hc^1(0)}\dmu_{\Hc^1(\kappa')},
\end{equation*}
where $C > 0$ is chosen so that $\nu_{z,I}$ has mass 1. For notational convenience set $I_0 = [1/4,3/4]$, and let $\nu_h = \nu_{ih,I_0}$.

\begin{rmk}
    We consider torus splittings, as opposed to more general surgeries, due only to their ubiquity: if $\Cc$ is a component of a stratum whose surfaces generically admit a splitting into two subsurfaces of genus $g_1,g_2 \ge 1$ respectively with $g_1+g_2 = g$, then \cite{EskMasZor} implies that this also holds when $g_1 = 1$. However, the remainder of the proof of Theorem \ref{thm:NE} goes through without any additional complications for arbitrary $g_1,g_2$, so long as such a splitting exists generically.
\end{rmk}

\section{Shrinking targets}\label{sec:shrinkingtargets}

In this section, we produce the shrinking targets $(\Bc_h)_{h > 0}$. These targets will be small perturbations of torus splittings of ($g^t$-images of) a fixed boundary pair $(T_*,Y_*)$. All surfaces in $\Bc_h$ will contain an $h \times h$ horizontal annulus around which we may perform Dehn twists; the volume of these regions will be $h^{O(1)}$, which will be sufficiently large for our later estimates.

We begin with a lemma. Given a unit-area translation surface $S$ lying in some stratum $\Hc$, let $B_\delta^\Hc(S)$ denote the $\delta$-ball around $S$ in the unit-area locus $\Hc^1$. If $0 < \delta \ll_{S} 1$, this ball is embedded and homeomorphic to $\B_1^{2\dim_\C \Hc -1}$. When the ambient stratum is clear, we will omit it from the notation, and simply write $B_\delta(S) = B_\delta^{\Hc}(S)$.

A translation surface $S$ is \textit{rectangular one-cylinder} if the horizontal straight-line flow on $S$ is filled out by a single cylinder and this cylinder admits a vertical crossing curve. Developing a horizontal one-cylinder surface to $\C$ yields an axis-aligned rectangle whose vertical flow is the suspension of an interval exchange transformation. We require the following lemma due to Kontsevich-Zorich \cite{KonZor}.

\begin{lemma}[\cite{KonZor}, Lemma 18]\label{lemma:KZ1cyl}
    There exists a unit-area rectangular one-cylinder surface in any connected component of any stratum.
\end{lemma}

\begin{lemma}\label{lemma:deltadefs}
    Let $S_*$ be a unit-area rectangular one-cylinder surface. For all $0 < \delta \ll_{S_*} 1$, the following holds. The ball $B_\delta(S_*)$ is homeomorphic to a Euclidean ball, and for each surface $Z \in B_\delta(S_*)$, $Z$ admits a polygonal presentation in $\C$ whose top and bottom boundaries are graphs of piecewise linear functions $f_Z^\pm$, with slope $\lesssim_{S_*} \delta$ and satisfying $f_Z^+ - f_Z^- \gtrsim_{S_*} 1$. If $\zeta \in \C$ is the displacement from the bottom-left corner to the bottom-right corner of this polygon, then $|\zeta - \mathrm{circ}(S_*)| \lesssim_{S_*} \delta$, where $\mathrm{circ}(S_*)$ is the circumference of the horizontal cylinder on $S_*$.
\end{lemma}
\begin{proof}
    Assume $\delta$ is sufficiently small that a neighborhood of $S_*$ is given in period coordinates. Triangulate the rectangular polygonal presentation of $S_*$ in $\C$. The top and bottom sides of the rectangle in $\C$ are broken up into segments; since each of these segments have length $\gtrsim_{S_*} 1$, deforming $S_*$ in a neighborhood changes the slope of these segments by $\lesssim_{S_*} \delta$. In particular, the tops and bottoms on the deformed surface are still piecewise linear of slope $\lesssim_{S_*} \delta$. Since the top and bottom of the rectangle are $\gtrsim_{S_*} 1$-separated, assuming $0 < \delta \ll_{S_*} 1$ they remain $\gtrsim_{S_*} 1$-separated after a $\delta$-deformation. Moreover, since the polygon has finitely many sides and each side has been perturbed by $\lesssim_{S_*} \delta$, the translation vector $\zeta_{S*} = \mathrm{circ}(S_*)$ from the bottom-left corner to the bottom-right corner changes by an additive error of $\lesssim_{S_*} \delta$.
\end{proof}

\begin{figure}[H]
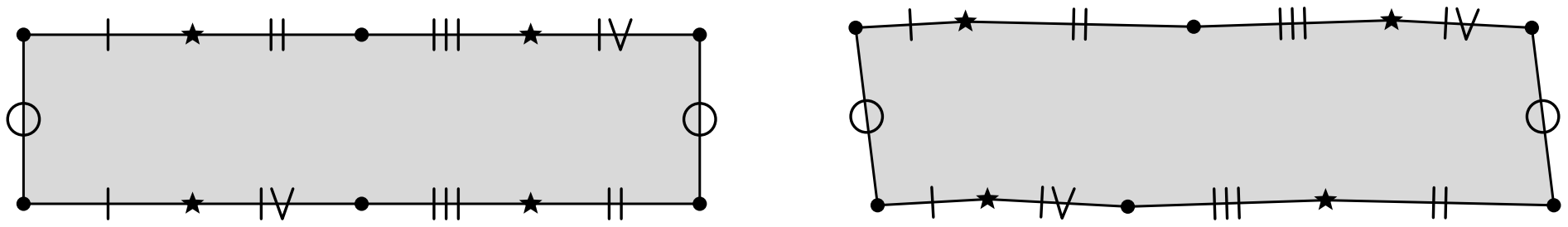

    \centering
    \HOOPairFig{0.75}
    \caption{A rectangular one-cylinder surface in $\Hc(1,1)$, and a perturbation. The top and bottom boundaries are the graphs $f^\pm$, and $\zeta$ is the complex distance between the bottom-left and bottom-right corner}
    \label{fig:onecylinderH11}
\end{figure}

Now, we fix some reference surfaces $T_* \in \Hc^1(0)$ and $Y_* \in \Hc^1(\kappa')$ as follows. To start, set
\begin{equation*}
    T_* = \C/\bigl( 10^{2}\Z + i10^{-2}\Z \bigr).
\end{equation*}
That is, $T_*$ is the unit-area rectangular horizontal one-cylinder torus with width $10^2$ and height $10^{-2}$. We also let $Y_* \in \Hc^1(\kappa')$ be a rectangular horizontal one-cylinder surface of width $1$. The torus $T_*$ is fixed independent of all other parameters, whereas all implicit constants which follow will depend on the particular choice of $Y_*$. Recall that, by Convention \ref{conv:prong}, all our surfaces (in particular $Y_*$) have a marked zero and designated prong out of this zero.

Now, fix some $0 < \epsilon_0 \ll_{Y_*} 1$, and for $0 < h \ll_{Y_*,\epsilon_0} 1$ define the \textit{shrinking targets} $\Bc_h \subseteq \splittings_{ih,I_0}$ given in product coordinates by
\begin{equation*}
    \Bc_h = \left\{ (ih,a,T,Y) \in \splittings_{ih,I_0} :  T \in g^{-\log h} B_{\epsilon_0h^2}(T_*),\, Y \in g^{-\log h} B_{\epsilon_0h^2}(Y_*) \right\}
\end{equation*}
Pulling back by $g^{\log h}$, we see that $g^{\log h}\Bc_h$ has surfaces with slits of length $h^2 \ll 1$ in some fixed small neighborhood of $(T_*,Y_*)$, and so in particular choosing $\epsilon_0,h$ small enough the conditional measure $\nu_{h}$ is defined globally on our surface in product coordinates, up to the prong matching data.

\begin{lemma}\label{lemma:dehntwists}
    Suppose $(X,\sfrak) \in \Bc_h$. Then there exists an embedded annulus $A \subseteq X$ defined in developing coordinates by
    \begin{equation*}
        f(x) < y < f(x) + h, \quad \quad f(x+\ell) = f(x) + w_0,
    \end{equation*}
    where $f$ is piecewise linear, $10h < \ell \lesssim h$, and both $w_0/\ell$ and all slopes of $f$ are of size $\lesssim_{Y_*} \epsilon_0$. The vertical cross-sections of $A$ are given by translations of the slits $\sfrak$. If $\gamma$ is the flat representative core curve of the annulus $A$, then the Dehn twists $\sfrak' = \sfrak + \gamma$ of $\sfrak$ about $\gamma$ lie entirely in $A$. Cutting $X$ along $\sfrak'$ cuts off a slit torus $T'^\circ$ satisfying
    \begin{equation}\label{eq:areadelta}
        \Area(T^\circ \Delta T'^\circ) \le \Area(A) \lesssim_{Y_*} h^2.
    \end{equation}
    We have $\hol_X(\sfrak') = \ell + iw$, where $w = h + w_0$. Moreover, $0 < w/\ell < 1/4$. The splitting $\sfrak'$ is multiplicity two.
\end{lemma}
\begin{proof}
    Let us work first on the surface $(X^h,\sfrak^h) = g^{\log h}(X,\sfrak)$. On this surface $\sfrak^h$ is vertical of length exactly $h^2$; moreover, after performing surgery to collapse $\sfrak^h$, and rescaling both to unit-area, we obtain two surfaces $T^h,Y^h$ which are $\epsilon_0h^2$-close to $T_*,Y_*$ respectively. We may assume that both $T^h,Y^h$ are given by polygonal presentations as in Lemma \ref{lemma:deltadefs}. Moreover $T^h,Y^h$ are the unit-area rescalings of the subsurfaces in the torus splitting $\sfrak^h$ of $X^h$.

    On the $T^h$-factor, open the marked point to a vertical slit of height $a^{-1/2}h^2$ emanating from the marked point at the origin and follow it along the bottom face of the parallelogram; call this strip $A_{T^h}$. On the $Y^h$-factor, cutting along the vertical prongs out of the distinguished zero partitions the bottom strip into $q$ sub-strips of height $(1-a)^{-1/2}h^2$, and opening the zero corresponds to regluing these sub-strips in some order. Track the distinguished vertical prong along this regluing; let $A_{Y^h}$ be the resulting strip (the remainder of the strips may reglue nontrivially, but for us this is immaterial).

    This process yields on the torus splitting of $(X^h,\sfrak^h)$ an annulus $A = a^{1/2}A_{T^h} \cup (1-a)^{1/2}A_{Y^h}$, after gluing back along the slits. This annulus has piecewise linear boundary, with boundary graph $f_{X^h}$ being the concatenation of $a^{1/2}f_{T^h}^-$ with some portion of $(1-a)^{1/2}f_{Y^h}^-$ (coming from opening the zero). Note that the horizontal period $\ell^h$ of this annulus is at least $10$, and is at most $\lesssim_{Y_*} 1$, since $a \in [1/4,3/4]$ and the surfaces $T_*,Y_*$ are fixed, with $T_*$ having horizontal period at least $100$. Moreover, the vertical displacement $w_0^h$ running from one side of the annulus to the other is of size $w_0^h \lesssim_{Y_*} \epsilon_0h^2$, by Lemma \ref{lemma:deltadefs}. Thus, assuming all parameters were chosen large, we have $w_0^h/\ell^h$ and all slopes of $f_{X^h}$ are $\lesssim_{Y_*} \epsilon_0h^2$.

    Now, consider the Dehn twist $\sfrak'^h = \sfrak^h + \gamma$, with $\gamma$ the core curve of the annulus. We claim $\sfrak'^h\subseteq A$ lies entirely inside the annulus. Indeed, it is clear to see from Lemma \ref{lemma:deltadefs} that, by assuming $0 < \epsilon_0 \ll_{Y_*} 1$, the straight geodesic going from the bottom-left to top-right corner of the polygonal presentation of $A$ remains entirely inside it. In holonomy, we have
    \begin{equation*}
        \hol_{X^h}(\sfrak'^h) = \begin{bmatrix}
            \ell^h \\
            h^2 + w_0^h
        \end{bmatrix}.
    \end{equation*}
   Since Dehn twists preserve topological types of curves, $\sfrak'^h$ also defines a new torus splitting $\sfrak'^h$ on $X^h$, and pulling back yields a new torus splitting $\sfrak'$ on $X$. Since $\ell = h\ell^h$, $w_0 = h^{-1}w_0^h$, and $g^{\log h}$ changes angles by at most $\lesssim h^{-2}$, most of the computations on $X^h$ immediately imply the corresponding ones on $X$. To see $0 < w/\ell < 1/4$, we note
    \begin{equation*}
        \frac{w}{\ell} = \frac{h+w_0}{h\ell^h} < \frac{h(1+O_{Y_*}(\epsilon_0))}{10h} < \frac{1}{4}
    \end{equation*}
    for small $\epsilon_0$, and moreover $\ell > 0$ and $1+O_{Y_*}(\epsilon_0) > 0$.
    
    The difference between the starting torus $T^\circ \subseteq X$ and the new torus $T'^\circ$ obtained by Dehn twisting will occur only in the annulus $A$; since $\Area(A) = h\ell \lesssim_{Y_*} h^2$, we also have $\Area(T^\circ \Delta T'^\circ) \lesssim_{Y_*} h^2$. Moreover it is clear that $\sfrak'$ is multiplicity two whenever $\sfrak$ is. Indeed, if a third saddle connection $\alpha$ were homologous to $\sfrak'$, then it would have the same holonomy and have algebraic intersection number 1 with the core curve $\gamma$; the slope bounds on $f$ imply that $\alpha$ lies entirely inside $A$, after which pulling back the Dehn twist would produce a third saddle connection homologous to $\sfrak$, a contradiction.
\end{proof}

\begin{figure}[H]
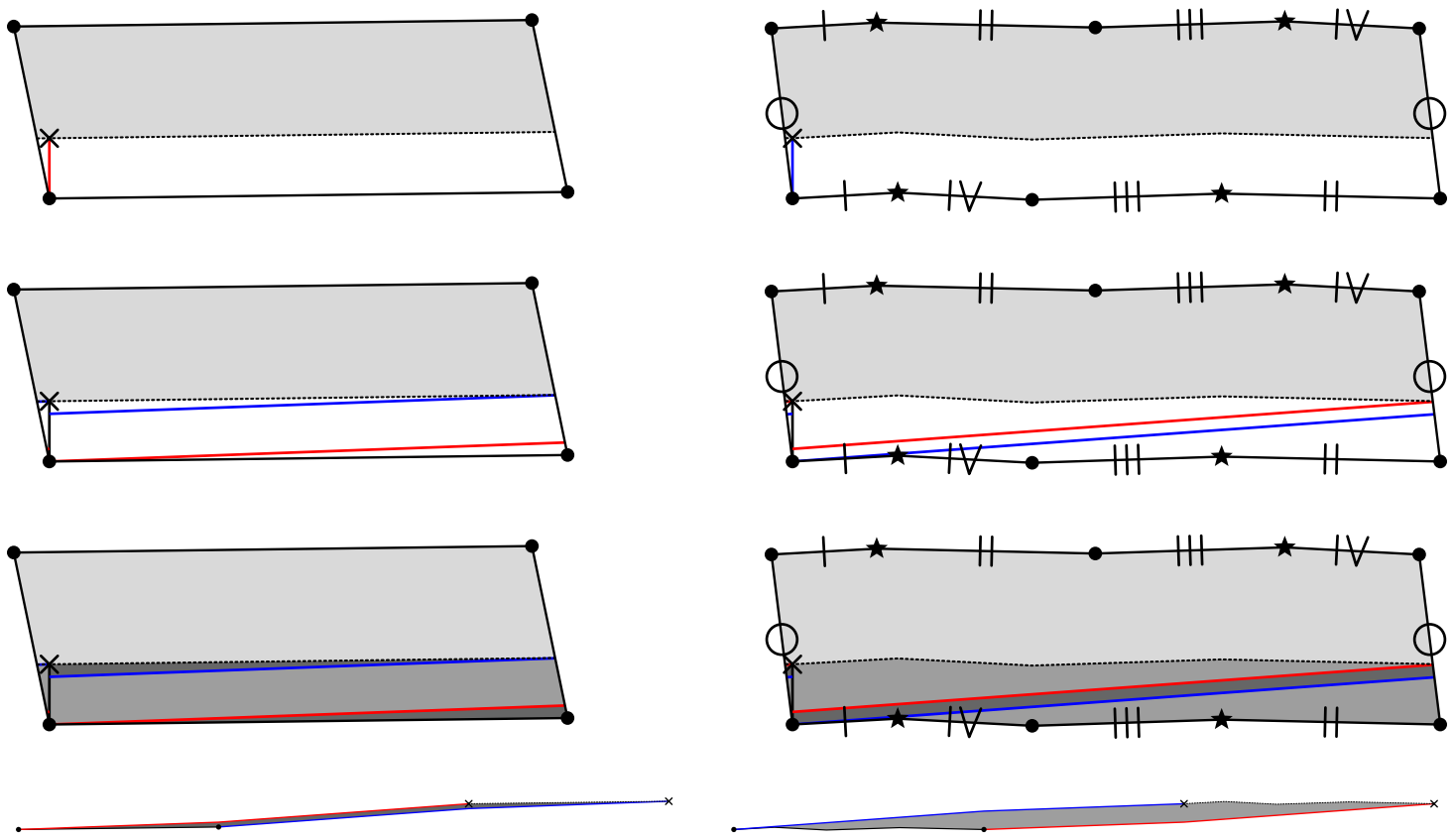

    \centering
    \HOOStackFig{0.6}
    \caption{Twisting $T^\circ$ about the annulus $A$.}
    \label{fig:twisting}
\end{figure}

\section{Spectral gaps and variance estimates}\label{sec:independence}

In this section, we prove some quantitative estimates on ``thin-part equidistribution.'' Throughout, we will have two scales, being $h$ and $R$. We should think of $R$ as being exponentially larger than $h^{-1}$, so that polynomial losses in $h$ can be absorbed. We begin with the following easy lemma.

\begin{lemma}
    For all $0 < \epsilon_0 \ll_{Y_*} 1$ sufficiently small and all $0 < h < 1$, we have
    \begin{equation*}
        \nu_{h}(\Bc_h) \asymp_{Y_*,\epsilon_0} h^{4d-8}.
    \end{equation*}
\end{lemma}
\begin{proof}
    This follows from estimating volumes in period coordinates.
\end{proof}

Now, assume $(X,\sfrak) \in \splittings_{ih,I_0}$, and for $0 < h < 1$ and $R \ge 1$ define
\begin{equation*}
    N_{h,R}(X,\sfrak) = \left| \bigl\{ s \in [R,2R] \cap \Z : (u_sX,\sfrak) \in \Bc_h \bigr\} \right|.
\end{equation*}
In expectation, we see that $N_{h,R}(X,\sfrak)$ is approximately $R$ times the volume of $\Bc_h$.

\begin{lemma}\label{lemma:lotsofsaddlesinmean}
    For all $0 < h \ll_{Y_*,\epsilon_0} 1$ and $R \ge 1$,
    \begin{equation*}
        \int_{\splittings_{ih,I_0}} N_{h,R}(X,\sfrak)\dnu_{h}(X,\sfrak) \asymp_{Y_*,\epsilon_0} h^{4d-8}R.
    \end{equation*}
\end{lemma}
\begin{proof}
    This follows from unpacking definitions:
    \begin{equation*}
        \int_{\splittings_{ih,I_0}} N_{h,R}(X,\sfrak)\dnu_{h}(X,\sfrak) = \sum_{s \in [R,2R] \cap \Z} \int_{\splittings_{ih,I_0}} \ind_{\Bc_h}(u_sX,\sfrak)\dnu_{h}(X,\sfrak) \sim R\dnu_{h}(\Bc_h),
    \end{equation*}
    since $\nu_{h}$ is $u_s$-invariant.
\end{proof}

We would like to convert Lemma \ref{lemma:lotsofsaddlesinmean} to an approximation which holds on all but an exponentially small subset of $\Hc^1(\kappa)$. For this, we will need to use the \textit{spectral gap} of the $\SL_2(\R)$-action on $L^2(\Hc^1(0) \times \Hc^1(\kappa'))$.

Suppose $\SL_2(\R)$ acts ergodically by measure-preserving transformations on some probability space $(\Omega,\rho)$; this action induces a unitary representation $G \acts L^2(\Omega,\rho)$ given by $g\psi = \psi \circ g$.\footnote{Here, we abuse notation slightly and write $g\psi$ for the \textit{right} action of $\SL_2(\R)$ on $L^2$.} Ergodicity implies that the subrepresentation $L_0^2(\Omega,\rho)$ of mean-zero functions has no copies of the trivial representation. The action admits a \textit{spectral gap} if the trivial representation is not weakly contained in $L_0^2(\Omega,\rho)$. Avila-Gou\"ezel-Yoccoz \cite{AviGouYoc} established the spectral gap for the $\SL_2(\R)$-action on moduli space.

\begin{thm}[\cite{AviGouYoc}, Corollary 1.1, \cite{AviGou}, Theorem 2.3]\label{thm:AviGouYoc}
    The action of $\SL_2(\R)$ on any connected component $\Cc^1$ of a stratum has spectral gap.
\end{thm}

Let $\del_\theta$ denote the infinitesimal rotational derivative, acting (unboundedly) on $L^2(\Omega,\rho)$ by
\begin{equation}\label{eq:Ksmoothdef}
    \del_\theta \psi = \lim_{\theta \to 0} \frac{1}{\theta}(\psi \circ r_\theta - \psi).
\end{equation}
A function $\psi \in L^2(\Omega,\rho)$ is \textit{smooth} if the limit \eqref{eq:Ksmoothdef} exists, in which case its associated \textit{Sobolev norm} is
\begin{equation*}
    \Sc(\psi)^2 = \norm{\psi}_{L^2}^2 + \norm{\del_\theta \psi}_{L^2}^2.
\end{equation*}

\begin{thm}[\cite{NevRuhWei}, Theorem~3.2]\label{thm:NevRuhWei}
    Suppose $\SL_2(\R)$ acts on $(\Omega,\rho)$ with a spectral gap. Then there exists $\lambda > 0$ so that the following holds. For any $g \in \SL_2(\R)$ and any smooth $\psi_1,\psi_2 \in L^2(\Omega,\rho)$ with $\psi_2$ being mean zero,
    \begin{equation*}
        |\inner{g\psi_1}{\psi_2}| \lesssim \norm{g}^{-\lambda}\Sc(\psi_1)\Sc(\psi_2).
    \end{equation*}
    In particular, we have
    \begin{equation*}
        \left| \inner{u_s\psi_1}{\psi_2} \right| \lesssim (1+|s|)^{-\lambda} \Sc(\psi_1)\Sc(\psi_2).
    \end{equation*}
\end{thm}

\begin{prop}\label{prop:effcounting}
    There exists some $0 < \lambda \ll 1$ so that the following holds. For all $0 < h \ll_{Y_*,\epsilon_0} 1$ and all $R \ge 1$, there is a measurable subset $\Ec_{h,R} \subseteq \splittings_{ih,I_0}$ satisfying:
    \begin{enumerate}[label=(\roman*)]
        \item $\nu_{h}(\Ec_{h,R}) \lesssim_{Y_*,\epsilon} h^{-O(1)}R^{-\lambda}$, and;
        \item For every $(X,\sfrak) \in \splittings_{ih,I_0} \setminus \Ec_{h,R}$,
        \begin{equation*}
            N_{h,R}(X,\sfrak) \gtrsim_{Y_*,\epsilon_0} h^{O(1)}R.
        \end{equation*}
    \end{enumerate}
\end{prop}
\begin{proof}
    To begin, choose a bump function $\chi_{T_*} \in C_c^\infty(\Hc^1(0))$ (resp. $\chi_{Y_*} \in C_c^\infty(\Hc^1(\kappa'))$) satisfying
    \begin{equation*}
        \ind_{B_{\epsilon_0h^2/2}(T_*) }\le \chi_{T_*} \le \ind_{B_{\epsilon_0h^2}(T_*) } \quad \mathrm{and} \ind_{B_{\epsilon_0h^2/2}(Y_*) }\le \chi_{Y_*} \le \ind_{B_{\epsilon_0h^2}(Y_*)},
    \end{equation*}
    and let $\chi(T,Y) = \chi_{T_*}(T)\chi_{Y_*}(Y)$. Set $\psi_{S_*} = \chi_{S_*} \circ g^{\log h}$ and $\psi = \psi_{T_*}\psi_{Y_*}$. Also define
    \begin{equation*}
        \Psi(X,\sfrak) = \sum_{s \in [R,2R] \cap \Z} (\psi \circ u_s)(X,\sfrak).
    \end{equation*}
    Then
    \begin{equation*}
        N_{h,R}(X,\sfrak) = \sum_{s \in [R,2R] \cap \Z} \ind_{\Bc_h}(u_sX,\sfrak) \ge \Psi(X,\sfrak).
    \end{equation*}
    By applying Chebyshev's inequality and Lemma \ref{lemma:lotsofsaddlesinmean}, we see $\E\Psi \gtrsim h^{O(1)}R$ and
    \begin{equation*}
        \P\bigl( N_{h,R} \gtrsim_{Y_*,\epsilon_0} h^{O(1)}R \bigr) \ge 1 - Ch^{-O(1)}\Var(\Psi)R^{-2}
    \end{equation*}
    for some $C \gg_{Y_*,\epsilon_0} 1$ fixed. Our goal is thus to show $\Var(\Psi) \lesssim h^{-O(1)}R^{2-\lambda}$ for some $\lambda > 0$.

    We have
    \begin{equation*}
        \Var(\Psi) = \int_{\splittings_{ih,I_0}} \left| \sum_{s \in [R,2R] \cap \Z} \bigl( u_s\psi - \Bar{\psi} \bigr) \right|^2\dnu_{h} = \sum_{s,t \in [R,2R] \cap \Z}\inner{u_{s-t}\psi}{\psi - \Bar{\psi}},
    \end{equation*}
    where $\Bar{\psi} = \int \psi$, since the remaining terms cancel after expanding the square and using $u_s$-invariance. Now, we apply Theorems \ref{thm:AviGouYoc} and \ref{thm:NevRuhWei}. Expand
    \begin{equation*}
        \psi - \Bar{\psi} = \psi_{T_*}\psi_{Y_*} - \Bar{\psi}_{T_*}\Bar{\psi}_{Y_*} = \psi_{T_*}(\psi_{Y_*} - \Bar{\psi}_{Y_*}) + \Bar{\psi}_{Y_*}(\psi_{T_*} - \Bar{\psi}_{T_*}).
    \end{equation*}
    Then we may decompose $\inner{u_{s-t}\psi}{\psi - \Bar{\psi}}$ as
    \begin{align*}
        &\int_{I_0} \int_{\Hc^1(0)} \psi_{T_*} (u_{s-t}\psi_{T_*}) \left[ \int_{\Hc^1(\kappa')} (u_{s-t}\psi_{Y*})(\psi_{Y_*} - \Bar{\psi}_{Y_*}) \dmu_{\Hc^1(\kappa')} \right] \dmu_{\Hc^1(0)} a(1-a)^{d-4}\da \\
        & \quad + \int_{I_0}\int_{\Hc^1(\kappa')} \Bar{\psi}_{Y_*} (u_{s-t}\psi_{Y_*}) \left[ \int_{\Hc^1(0)} (u_{s-t}\psi_{T*})(\psi_{T_*} - \Bar{\psi}_{T_*}) \dmu_{\Hc^1(0)} \right] \dmu_{\Hc^1(\kappa')}a(1-a)^{d-4}\da.
    \end{align*}
    Since $\psi_{S_*} - \Bar{\psi}_{S_*}$ is mean zero, we may apply Theorem \ref{thm:NevRuhWei} to deduce
    \begin{equation*}
        \left| \inner{u_{s-t}\psi}{\psi - \Bar{\psi}} \right| \lesssim (1+|s-t|)^{-\lambda}\Sc(\psi)^2
    \end{equation*}
    It is straightforward to see that $\Sc(\psi)\lesssim_{Y_*,\epsilon_0} h^{-O(1)}$, and so a dyadic decomposition shows
    \begin{align}
        \sum_{s,t \in [R,2R] \cap \Z} (1+|s-t|)^{-\lambda}\Sc(\psi_1)\Sc(\psi_2) &\lesssim_{Y_*,\epsilon_0} h^{-O(1)}\sum_{s,t \in [R,2R] \cap \Z} (1+|s-t|)^{-\lambda} \notag \\
        &\lesssim_{Y_*,\epsilon_0} h^{-O(1)}R^{2-\lambda}\log R. \label{eq:powersaving}
    \end{align}
    Replacing $\lambda$ with $\lambda/2$ completes the proof.
\end{proof}

We will also need a conditional measure estimate. Suppose $(X,\sfrak) \in \Bc_h$, and let $A,\gamma,\ell,w,\sfrak'$ be as in Lemma \ref{lemma:dehntwists}. Fix $\frac{1}{2}h < h' < h$, and define the \textit{transfer matrix}
\begin{equation*}
    T_{h'}(\ell,w) = \frac{1}{h'}\begin{bmatrix}
        w & -\ell \\
        \frac{h'^2 - w^2}{\ell} & w
    \end{bmatrix}.
\end{equation*}
We define the corresponding \textit{transfer operator} $\widehat{T}_{h,h'}$ by
\begin{equation}\label{eq:thatdef}
    \widehat{T}_{h,h'}(X,\sfrak) = T_{h'}(\ell,w)(X,\sfrak').
\end{equation}
That is, $\widehat{T}_{h,h'}$ changes the splitting $\sfrak \to \sfrak'$ by a Dehn twist about $\gamma$, and then applies the appropriate transfer matrix. The following lemma is a straightforward computation.

\begin{lemma}\label{lemma:transferestimates}
    The transfer operator $\widehat{T}_{h,h'} \colon \Bc_h \to \splittings_{ih',[1/8,7/8]}$ is locally continuous. Moreover, $T_{h'}(\ell,w)$ has determinant 1, condition number $\lesssim_{Y_*,\epsilon_0} 1$, and
    \begin{equation*}
        T_{h'}(\ell,w) \cdot \hol_X(\sfrak') = ih', \quad \quad T_{h'}(\ell,w) \cdot \hol_X(\sfrak) = \frac{h}{h'}\bigl( -\ell + iw \bigr).
    \end{equation*}
\end{lemma}

\begin{lemma}\label{lemma:transfermeasest}
    For $0 < h \ll_{Y_*,\epsilon_0} 1$ and $\frac{1}{2}h < h' < h$, we have
    \begin{equation}\label{eq:transfermeasest}
        (\widehat{T}_{h,h'})_*(\ind_{\Bc_h}\nu_{h}) \lesssim_{Y_*,\epsilon_0} h^{-O(1)}\nu_{ih',[1/8,7/8]}.
    \end{equation}
\end{lemma}
\begin{proof}
    Note that $\sfrak,\sfrak'$ are non-parallel, hence nonhomologous; extend to a basis $\{\sfrak,\sfrak',\zfrak_3,...,\zfrak_d\}$ for relative homology $H_1(M,\Sigma;\C)$. Note that the image of this basis under $T_{h'}(\ell,w)$ is a basis for $H_1(M',\Sigma';\C)$ of the same covolume. Marking $\sfrak$ at $X$ and $\sfrak'$ at $X'$, the derivative of $\widehat{T}_{h,h'}$ without a unit-area restriction acts by
    \begin{equation*}
        D_{(X,\sfrak)} \widehat{T}_{h,h'} = \begin{bmatrix}
            \mathrm{diag}(-\frac{h}{h'},\frac{h}{h'}) & 0 & 0 & \cdots \\
            * & T_{h'}(\ell,w) & 0 & \cdots \\
            * & 0 & T_{h'}(\ell,w) & \cdots \\
            \vdots & \vdots & \vdots & \ddots
        \end{bmatrix}
    \end{equation*}
    Disintegrating the volumes against the area factor (which is preserved by $\widehat{T}_{h,h'}$), we see that $|\Jac D_{(X,\sfrak)}\widehat{T}_{h,h'}| = (h/h')^2 \asymp 1$, and so $\widehat{T}_{h,h'}$ has uniformly bounded measure distortion locally. 
    
    Now, we need to upper bound the number of inverse sheets through a given $(X',\sfrak')$. But since $T_{h'}(\ell,w)$ has uniformly bounded condition number and uniquely determines the preimage slit $\sfrak$, we have
    \begin{equation*}
        \left| \widehat{T}_{h_n,h_{n+1}}^{-1}(X',\sfrak') \right| \lesssim \left| \left\{ \sigma \in \SC_{X'} : |\sigma| \lesssim h \right\} \right|.
    \end{equation*}
    The number of $O(h)$-short slits on $X'$ is $\lesssim \frac{h^2}{\sys(X')^2}$ by Vorobets \cite[Theorem 4.1]{Vor}. By construction, any surface $X \in \Bc_{h}$ has systole $\gtrsim h^{O(1)}$, and so $\sys(X') \gtrsim h^{O(1)}$ as well, completing the proof.
\end{proof}

\section{Performing the induction}\label{sec:induction}

Now, we explain the inductive construction of our nonergodic directions. We will organize this data into an infinite rooted tree $\widehat{\Gamma} = (\widehat{\Gamma}_n)_{n \ge 0}$; the infinite paths of this tree will correspond to non-ergodic directions.

\subsection{Choosing parameters}

Fix $K \gg_{Y_*,\epsilon_0} 1$ sufficiently large (relative to all prior implicit constants). Our scales will be given by
\begin{equation*}
    h_n = \frac{1}{n+K}, \quad \quad R_n = e^{(n+K)^2}.
\end{equation*}
Note that $\frac{1}{2}h_n < h_{n+1} < h_n$, and that $\sum_{n \ge 0} h_n^2$ converges. Let us define intervals $J_n \subseteq [0,1]$ by
\begin{equation*}
    J_0 = [1/3,2/3], \quad \quad J_{n+1} = J_n + [-C_{Y_*}h_n^2,C_{Y_*}h_n^2],
\end{equation*}
where $C_{Y_*} > 0$ is the implicit constant in \eqref{eq:areadelta}. We may assume $K$ is sufficiently large that $J_n \subseteq I_0$ for all $n$.

\subsection{The base case}

As a base case, suppose $(X_0,\sfrak_0)\in \splittings_{ih_0,J_0} \setminus \Ec_{h_0,R_0}$. Note that this set of surfaces has positive $\nu_{h_0}$-measure. We say that $(X_0,\sfrak_0)$ is generation zero, and let $\widehat{\Gamma}_0 = \{(X_0,\sfrak_0)\}$.

\subsection{The inductive step}

Each generation-$n$ surface will be obtained as a torus splitting of an $\SL_2(\R)$-image of $X$, through a sequence of $u_s$- and $\widehat{T}_{h_n,h_{n+1}}$-moves. Suppose $(X_n,\sfrak_n) \in \splittings_{ih_n,J_n}$ is a generation-$n$ surface, and $s \in [R_n,2R_n] \cap \Z$ is such that $(u_sX_n,\sfrak_n) \in \Bc_{h_n}$. Combining Lemmas \ref{lemma:dehntwists} and \ref{lemma:transferestimates}, we see that the surface
\begin{equation*}
    (X_{n+1},\sfrak_{n+1}) = \widehat{T}_{h_n,h_{n+1}}(u_sX_n,\sfrak_n)
\end{equation*}
obtained by changing the marking and renormalizing, in fact lies in $\splittings_{ih_{n+1},J_{n+1}}$. We keep $(X_{n+1},\sfrak_{n+1})$ as an $(n+1)$-st generation surface if it does not land in $\Ec_{h_{n+1},R_{n+1}}$, and otherwise we discard it. Thus,
\begin{equation*}
    \widehat{\Gamma}_{n+1} = \left\{ \widehat{T}_{h_n,h_{n+1}}(u_sX_n,\sfrak_n) : \text{$(X_n,\sfrak_n) \in \widehat{\Gamma}_n$, $s \in [R_n,2R_n] \cap \Z$, $\widehat{T}_{h_n,h_{n+1}}(u_sX_n,\sfrak_n) \notin \Ec_{h_{n+1},R_{n+1}}$} \right\}.
\end{equation*}
We draw a directed edge $(X_n,\sfrak_n) \to (X_{n+1},\sfrak_{n+1})$.

\subsection{Growth rate of the graph}

Given $(X,\sfrak) \in \splittings_{h_n}$ and a subset $E \subseteq \splittings_{ih_{n+1},I_0}$, define
\begin{equation*}
    M_{n,E}(X,\sfrak) = \left|\left\{ s \in [R_n,2R_n] \cap \Z : (u_sX,\sfrak) \in \Bc_{h_n},\ \widehat{T}_{h_n,h_{n+1}}(u_sX,\sfrak) \in E \right\}\right|.
\end{equation*}

\begin{lemma}\label{lemma:Markov}
    For each $n \ge 0$ and each $E \subseteq \splittings_{ih_{n+1},I_0}$,
    \begin{equation*}
        \nu_{h_n} \bigl(\{ (X,\sfrak) \in \splittings_{ih_n,I_0} : M_{n,E}(X,\sfrak) \gtrsim  h_n^{O(1)}R_n \} \bigr) \lesssim h_n^{-O(1)}\nu_{h_{n+1}}(E).
    \end{equation*}
\end{lemma}
\begin{proof}
    By Markov's inequality,
    \begin{equation*}
         \nu_{h_n} \bigl( \{(X,\sfrak) \in \splittings_{ih_n,I_0} : M_{n,E}(X,\sfrak) \gtrsim  h_n^{O(1)}R_n \} \bigr) \lesssim h_n^{-O(1)}R_n^{-1}\int_{\splittings_{ih_n,I_0}} M_{n,E}(X,\sfrak)\dnu_{h_n}(X,\sfrak).
    \end{equation*}
    Then $u_s$-invariance of the conditional measure $\nu_{h_n}$ and Lemma \ref{lemma:transfermeasest} imply
    \begin{equation*}
        \int_{\splittings_{ih_n,I_0}} M_{n,E}(X,\sfrak)\dnu_{h_n}(X,\sfrak) = \sum_{s \in [R_n,2R_n] \cap \Z}\nu_{h_n}\bigl(u_s^{-1}\widehat{T}_{h_n,h_{n+1}}^{-1}E \bigr) \lesssim h_n^{-O(1)}R_n\nu_{h_{n+1}}(E),
    \end{equation*}
    completing the proof.
\end{proof}

\begin{prop}\label{prop:seeds}
    There exist a positive $\nu_{h_0}$-proportion of surfaces $(X_0,\sfrak_0) \in \splittings_{ih_0,J_0} \setminus \Ec_{h_0,R_0}$ with torus area in $[1/3,2/3]$, and which further satisfy the following property. After pruning, each $(X_n,\sfrak_n) \in \widehat{\Gamma}_n$ has at least $c_0 h_n^{O(1)}R_n$ children, for some $0 < c_0 \ll_{Y_*,\epsilon_0} 1$.
\end{prop}
\begin{proof}
    Our goal is to prune out all vertices with fewer than $c_0h_n^{O(1)}R_n$ children. We will do this by reverse induction on the generation.

    Fix some $N \ge 0$, and let $E_N^N = \Ec_{h_N,R_N}$. For $0 \le n < N$, set
    \begin{equation*}
        E_n^N = \Ec_{h_n,R_n} \cup \left\{ (X,\sfrak) : M_{n,E_{n+1}^N}(X,\sfrak) \ge c_0h_n^{O(1)}R_n \right\}.
    \end{equation*}
    Then $(E_0^N)_{N \ge 0}$ form an increasing family in $\splittings_{ih_0,I_0}$, whose union $E = \bigcup_{N \ge 0} E_0^N$ contains the splittings $(X_0,\sfrak_0)$ which do not admit a tree of the desired form. By repeatedly applying Lemma \ref{lemma:Markov},
    \begin{equation*}
        \nu_{h_0}(E_0^N) \le \nu_{h_0}(\Ec_{h_0,R_0}) + Ch_0^{-O(1)}\nu_{h_1}(E_1^N) \le \sum_{n=0}^N C^n (h_1 \cdots h_n)^{-O(1)}\nu_{h_n}(\Ec_{h_n,R_n}),
    \end{equation*}
    for some $C \gg_{Y_*,\epsilon_0} 1$. By Proposition \ref{prop:effcounting}, for $0 < c_0 \ll_{Y_*,\epsilon_0} 1$ there exists $C' \gg 1$ for which
    \begin{equation*}
        \nu_{h_0}(E_0^N) \le \sum_{n=0}^N \exp\bigl(C'n \left(\log C + \log(n+K) \right) \bigr)\exp\bigl( - \lambda (n+K)^2 \bigr).
    \end{equation*}
    By taking $K$ sufficiently large, this sum can be made arbitrarily small uniformly in $N$, as desired.
\end{proof}

\section{Concluding non-ergodicity and the proof of Theorem \ref{thm:NE}}\label{sec:concluding}

Fix $(X_0,\sfrak_0)$ as in Proposition \ref{prop:seeds}. Recall that, for a generation-$n$ splitting $(X_n,\sfrak_n)$, the underlying translation surface $X_n$ is an $\SL_2(\R)$-image of $X_0$; we let $g_{X_n} \in \SL_2(\R)$ be such that $g_{X_n}X_0 = X_n$. Set $\ebf_1 = (1,0)$ and $\ebf_2 = (0,1)$. For a vertex $v = (X_n,\sfrak_n)$, set
\begin{equation*}
    \theta_{v} = \measuredangle(g_{X_n}^{-1}\ebf_2), \quad \quad L_v = |g_{X_n}^{-1}\ebf_2|.
\end{equation*}
That is, $\theta_v  $ is the angle of $\sfrak_n$ on $X_0$, and $h_nL_{v_n}$ is its length. 

We will momentarily work projectively, and consider angles in $\RP^1 = \S^1/\{\pm 1\}$ in place of $\S^1$ (alternatively, one must rotate by $(-1)^n$ at generation $n$). This will not change whether or not the resulting limiting direction is uniquely ergodic, since $\varphi_\theta^t$ is uniquely ergodic on $X$ if and only if $\varphi_{\theta + \pi}^t = \varphi_\theta^{-t}$ is.

\begin{lemma}\label{lemma:technicallemma}
    Assume $K \gg_{Y_*,\epsilon_0} 1$ is chosen sufficiently large relative to all other parameters. Then for each $(X_0,\sfrak_0)$ as in Proposition \ref{prop:seeds}, the following statements hold.
    \begin{enumerate}[label=(\roman*)]
        \item For each edge $v_n \to v_{n+1}$, we have $L_{v_{n+1}} \asymp R_nL_{v_n}$. In particular, we have
        \begin{equation}\label{eq:Lvestimate}
            C^{-n} \le \frac{L_{v_n}}{R_0\cdots R_{n-1}} \le C^n
        \end{equation}
        for some absolute constant $C = O(1)$.
        \item If $\xi = (v_n)_{n \in \N} \in \del \widehat{\Gamma}$ is an infinite path through $\widehat{\Gamma}$, then the sequence of angles $\theta_{v_n}$ converges to a unique limit $\theta_\xi \in \RP^1$, and
        \begin{equation}\label{eq:limitingest}
            \dist(\theta_{v_n},\theta_\xi) \lesssim \frac{1}{L_{v_n}^2R_n}.
        \end{equation}
        In particular, for $C_0 \gg 1$ sufficiently large (independent of all other parameters), if we let $I_{v_n} \subseteq \RP^1$ be the arc centered at $\theta_{v_n}$ of radius $\frac{C_0}{L_{v_n}^2R_n}$, then $I_{v_{n+1}} \subseteq I_{v_n}$ whenever $v_n$ is a parent of $v_{n+1}$.
        \item If $\xi = (v_0,...,v_n,v_{n+1},...)$ and $\eta = (v_0,...,v_n,w_{n+1},...)$ are distinct infinite paths whose final common vertex is $v_n$, then
        \begin{equation}\label{eq:sepestimate}
            \dist(\theta_{v_{n+1}},\theta_{w_{n+1}}) \gtrsim \frac{1}{L_{v_n}^2R_{n}^2}.
        \end{equation}
        In particular,
        \begin{equation*}
            \dist(I_{v_{n+1}},I_{w_{n+1}}) \gtrsim \frac{1}{L_{v_n}^2R_n^2}.
        \end{equation*}
        \item Define the Cantor set $\Theta(X_0,\sfrak_0) \subseteq \RP^1$ by
        \begin{equation}\label{eq:cantorset}
            \Theta(X_0,\sfrak_0) = \bigcap_{n \ge 0} \bigcup_{v_n \in \widehat{\Gamma}_n} I_{v_n}.
        \end{equation}
        Then $\dim_H \Theta(X_0,\sfrak_0) \ge \frac{1}{2}$.
    \end{enumerate}
\end{lemma}
\begin{proof}
    Let us write $A_j = u_{-s_j}T_{h_{j+1}}(\ell_j,w_j)^{-1}$. Then $\norm{A_j} \asymp R_j$, and if $v \in \C$ is a unit vector sufficiently close to vertical (independent of all parameters), $A_jv$ has horizontal component of size $O(1)$, and
    \begin{equation*}
        |A_jv| = |A_j\ebf_2|(1+O(\measuredangle(v,\ebf_2))).
    \end{equation*}
    Note also that $A_j\ebf_2$ has vertical component of size $\asymp R_j$ and horizontal component of size $\lesssim 1$, hence $\measuredangle(A_j\ebf_2,\ebf_2) \lesssim R_j^{-1}$. By induction,
    \begin{equation*}
        L_{v_{n+1}} = |g_{X_{n+1}}^{-1}\ebf_2| = |A_0\cdots A_n\ebf_2| = \prod_{j=0}^n |A_j\ebf_2|(1+O(R_j^{-1})) = \bigl( \prod_{j=0}^n |A_j\ebf_2|\bigr)\exp\bigl( O \bigl( \sum_{j=0}^n R_j^{-1} \bigr) \bigr).
    \end{equation*}
    Since $\sum_{j=0}^\infty R_j^{-1} < \infty$, we see that $L_{v_{n+1}} \asymp |A_n\ebf_2|\bigl(\prod_{j=0}^{n-1}|A_j\ebf_2|\bigr) \asymp R_nL_{v_n}$, proving (i).
    
    Suppose $v_n$ is a parent of $v_{n+1}$. Then by (i) we have
    \begin{equation*}
        \sin\measuredangle(\theta_{v_n},\theta_{v_{n+1}}) = \frac{|g_{X_n}^{-1}\ebf_2 \wedge g_{X_{n+1}}^{-1}\ebf_2|}{|g_{X_n}^{-1}\ebf_2||g_{X_{n+1}}^{-1}\ebf_2|} = \frac{|\ebf_2 \wedge u_s^{-1}T_{h_{n+1}}(\ell,w)^{-1}\ebf_2|}{|g_{X_n}^{-1}\ebf_2||g_{X_{n+1}}^{-1}\ebf_2|} \lesssim \frac{1}{L_{v_n}^2R_{n}}.
    \end{equation*}
    This proves the first inequality of (ii). To prove the second one, we note that the distance between $\theta_{v_n}$ and any angle $\alpha \in I_{v_{n+1}}$ is
    \begin{equation*}
        \dist(\theta_{v_n},\alpha) \lesssim \frac{1}{L_{v_n}^2R_n} + \frac{1}{L_{v_{n+1}}^2R_{n+1}} \lesssim \frac{1}{L_{v_n}^2R_n} \left(1 + \frac{1}{R_nR_{n+1}} \right),
    \end{equation*}
    and so for $C_0 \gg 1$ large enough we have $\alpha \in I_{v_n}$.

    To prove (iii), note that if one chooses two twists $s,t \in [R_n,2R_n] \cap \Z$, with associated slits $\sfrak_{n+1}^s,\sfrak_{n+1}^t$ of lengths and widths $\ell^s,w^s$ and $\ell^t,w^t$ respectively. Then on $X_n$, we have
    \begin{equation*}
        \hol_{X_n}(\sfrak_{n+1}^r) = \begin{bmatrix}
            \ell^r \\
            w^r - r\ell^r
        \end{bmatrix}.
    \end{equation*}
    for $r = s,t$. In particular, we have
    \begin{equation*}
        \bigl|\hol_{X_n}(\sfrak_{n+1}^s) \wedge \hol_{X_n}(\sfrak_{n+1}^t)\bigr| = \left| (s-t)\ell^s\ell^t + (\ell^sw^t-\ell^tw^s) \right|.
    \end{equation*}
    In particular, by the inequality $|w^r/\ell^r| < 1/4$ we see that
    \begin{equation*}
        \biggl|\bigl|\hol_{X_n}(\sfrak_{n+1}^s) \wedge \hol_{X_n}(\sfrak_{n+1}^t)\bigr| - |s-t|\ell^s\ell^t\biggr| \le \frac{1}{2}\ell^s\ell^t,
    \end{equation*}
    and since $|s-t| \ge 1$ for distinct $s,t \in [R_n,2R_n] \cap \Z$, it follows that
    \begin{equation*}
        \bigl|\hol_{X_n}(\sfrak_{n+1}^s) \wedge \hol_{X_n}(\sfrak_{n+1}^t)\bigr| \gtrsim h_{n+1}^2.
    \end{equation*}
    Since $X_n$ is an $\SL_2(\R)$-image of $X_0$, this determinant also holds on $X_0$. But $|\sfrak_{n+1}^r| \asymp h_{n+1}$, and so this says if $g_s,g_t \in \SL_2(\R)$ are the matrices associated to the generation $n+1$ surfaces $(X_{n+1},\sfrak_{n+1}^s)$ and $(X_{n+1},\sfrak_{n+1}^t)$ respectively, then
    \begin{equation*}
        |g_s^{-1}\ebf_2 \wedge g_t^{-1}\ebf_2| \gtrsim 1.
    \end{equation*}
    But then
    \begin{equation*}
        \measuredangle(g_s^{-1}\ebf_2, g_t^{-1}\ebf_2) \asymp \frac{|g_s^{-1}\ebf_2 \wedge g_t^{-1}\ebf_2|}{|g_s^{-1}\ebf_2||g_t^{-1}\ebf_2|} \gtrsim \frac{1}{L_{v_n}^2R_n^2},
    \end{equation*}
    showing the first half of (iii). To prove the second half, we note that 
    \begin{align*}
        \dist(I_{v_{n+1}},I_{w_{n+1}}) &= \dist(\theta_{v_{n+1}},\theta_{w_{n+1}}) - \frac{C_0}{R_{n+1}}\left( \frac{1}{L_{v_{n+1}}^2} + \frac{1}{L_{w_{n+1}}^2} \right) \\
        &\gtrsim \frac{1}{L_{v_n}^2R_n^2} - O\biggl(\frac{2C_0}{L_{v_n}^2R_{n}^2R_{n+1}}\biggr),
    \end{align*}
    which (for $K \gg 1$ chosen sufficiently large in relation to $C_0$) is still $\gtrsim \frac{1}{L_{v_n}^2R_n^2}$.

    Let us finally establish $\dim_H \Theta(X_0,\sfrak_0) = \frac{1}{2}$. This is a straightforward application of the mass distribution principle. Indeed, each parent has at least $m_n = c_0 h_n^{O(1)}R_n$ children by Proposition \ref{prop:seeds}, and each of the $n$-th generation intervals are at least $\epsilon_n \gtrsim \frac{1}{C^{2n}R_0^2 \cdots R_n^2}$-separated, by \eqref{eq:sepestimate} and \eqref{eq:Lvestimate}. By \cite[Example 4.6]{Fal},
    \begin{align*}
        \dim_H \Theta(X_0,\sfrak_0) &\ge \liminf_{n \to \infty} \frac{\log(m_0\cdots m_{n-1})}{-\log(m_n\epsilon_n)} \\
        &\ge \liminf_{n \to \infty} \frac{\log(R_0 \cdots R_{n-1}) + n\log(c_0) + O(\log(h_0\cdots h_{n-1}))}{2\log(R_0\cdots R_{n-1}) + 3\log(R_n) + 2n\log(C) - \log (c_0) + O(\log(h_n))}.
    \end{align*}
    Since $R_n$ grows like $\exp(n^2)$ and $h_0\cdots h_n$ grows like $\exp(-n\log n)$, all of the terms in the above limit are negligible besides the $\log(R_0\cdots R_{n-1})$-factor, and hence
    \begin{equation*}
        \dim_H \Theta(X_0,\sfrak_0) \ge \frac{1}{2},
    \end{equation*}
    as desired.
\end{proof}

\begin{proof}[Proof of Theorem \ref{thm:NE}]
    First, recall that the set of $(X_0,\sfrak_0) \in \splittings_{ih_0,[1/3,2/3]}$ for which we may apply Lemma \ref{lemma:technicallemma} has uniformly positive $\nu_{h_0}$-measure. Allowing $K$ to vary (while remaining sufficiently large) yields a subset of $\splittings$ with positive conditional measure on the slice consisting of all vertical slits; applying the $\SO(2)$-action (which does not change Hausdorff dimension of the nonergodic trajectories) then yields a set of positive $\hat{\mu}$-measure in $\splittings$. Projecting down to $\Hc^1(\kappa)$ and using ergodicity then implies this set has full $\mu_{\Hc^1(\kappa)}$-measure. Thus, it suffices to show that the surfaces $(X_0,\sfrak_0)$ of Lemma \ref{lemma:technicallemma} have $\dim_H \NE(X_0) = \frac{1}{2}$.
    
    We will show that $\Theta(X_0,\sfrak_0) \subseteq \NE(X_0)$ using Proposition \ref{prop:NUEcriterion}, which combined with Lemma \ref{lemma:technicallemma} will complete the proof. Suppose $\theta \in \Theta(X_0,\sfrak_0)$; then $\theta = \theta_\xi$ for some unique path $\xi = (v_n)_{n \ge 0}$ through the graph $\widehat{\Gamma}$. The associated subsurfaces $T_n$ will be cut tori on $X_0$, obtained by pulling back the slit torus on $v_n$ by the $\SL_2(\R)$-action. Equation \eqref{eq:areadelta} alongside convergence of $\sum_{n \ge 0} h_n^2$ guarantees that (b) holds, and since we chose our base surface to have torus area in $[1/3,2/3]$, we may assume that all torus areas lie in $[1/4,3/4]$ by further increasing $K$, so that (a) holds.

    It remains to show (c). To do so, we simply note that $\del T_n = \sfrak_n = \{\sigma_n^\pm\}$ for some $n$-th generation slit associated to a vertex $v_n$; by Lemma \ref{lemma:technicallemma}(i),(ii), we have
    \begin{equation*}
        |\sigma_n^\pm \wedge e^{i\theta}| = |\sigma_n^\pm|\sin\measuredangle(\theta_{v_n},\theta_\xi) \lesssim h_n L_{v_n}\frac{1}{L_{v_n}^2R_n}, 
    \end{equation*}
    which clearly tends to $0$ as $n \to \infty$, as desired.
\end{proof}

\subsection{Proofs of some corollaries}\label{subsec:corollaries}

In this section, we derive some straightforward corollaries of Theorem \ref{thm:NE}. We begin with Corollary \ref{cor:NUEDiv}, which follows immediately from the lower bound of Theorem \ref{thm:NE} alongside results of Masur \cite{Mas}.

\begin{proof}[Proof of Corollary \ref{cor:NUEDiv}]
    By combining Theorem \ref{thm:NE} with Theorem \ref{thm:Mascriterion}, we have
    \begin{equation*}
        \frac{1}{2} \le \dim_H \NE(X) \le \dim_H \NUE(X) \le \dim_H \Div(X)
    \end{equation*}
    for generic $X \in \Cc$. By Al-Saqban-Apisa-Erchenko-Khalil-Mirzadeh-Uyanik \cite[Theorem 1.8]{ASAEKMU},\footnote{This dimension bound is implicit in \cite{Mas}, and \cite{ASAEKMU} prove a dimension bound for a weaker property of \textit{divergence on average}.}
    \begin{equation*}
        \dim_H \Div(X) \le \frac{1}{2},
    \end{equation*}
    completing the proof. 
\end{proof}

Now, we turn to Corollary \ref{cor:slicing}. We will instead prove the following strengthening, which will be useful in later applications to interval exchange transformations.

\begin{cor}\label{cor:slicinggeneral}
    If $V \subseteq \Cc$ is nonempty open, then $\dim_H (\NE(\Cc) \cap V) = \dim_\R \Cc - \frac{1}{2}$.
\end{cor}

We will make use of the following well-known slicing inequality for Hausdorff dimension, proven for instance in Mattila \cite[Theorem 7.7]{Mat}. Let $H^s$ denote $s$-dimensional Hausdorff measure.

\begin{thm}\label{thm:Mat}
    Suppose $A \subseteq \R^{n+m}$ is Borel and $f \colon A \to \R^n$ is Lipschitz. Then for $0 \le s \le m$,
    \begin{equation*}
        \int_{\R^n} H^s(A \cap f^{-1}(y))\dy \lesssim_{m,f} H^{n+s}(A).
    \end{equation*}
\end{thm}

\begin{proof}[Proof of Corollary \ref{cor:slicinggeneral}]
    To start, we claim that for almost all $X \in \Cc$, we have $\dim_H(\NE(X) \cap I) = \frac{1}{2}$ for any nonempty open arc $I \subseteq \S^1$. This follows immediately from the fact that $\SL_2(\R)$ acts transitively on arcs in $\RP^1$.
    
    Athreya-Chaika \cite[Theorem 1.6]{AthCha} prove the upper bound $\dim_H \NE(\Cc) \le \dim_\R \Cc - \frac{1}{2}$. For the lower bound, choose $V \subseteq \Cc$ nonempty open, and consider the bundle $E \to \Cc$ given by
    \begin{equation*}
        E = \{ (X,\theta) \in \Cc \times \S^1 : r_\theta X \in\NE(\Cc) \cap V \}.
    \end{equation*}
    Then the fiber $E_X$ over $X$ is $\NE(X) \cap \{\theta : r_\theta X \in V\}$. Since $V$ is nonempty open, for almost every $X \in V$ the set $\{r_\theta X \in V\}$ contains a nonempty open arc, so $\dim_H E_X = \frac{1}{2}$.
    
    The smooth trivialization $(X,\theta) \mapsto (r_\theta X,\theta)$ sends $E$ to $\NE(V) \times \S^1$, so Theorem \ref{thm:Mat} implies
    \begin{equation*}
        \dim_H\NE(V) + \dim_H \S^1 \ge \dim_H(\NE(V) \times \S^1) = \dim_H(E) \ge \dim_H V + \frac{1}{2}.
    \end{equation*}
    Simplifying yields $\dim_H (\NE(V)) \ge \dim_\R \Cc - \frac{1}{2}$, as desired.
\end{proof}

\section{From full strata to components}\label{sec:components}

In this section, we remove Assumptions \ref{assm:connected} and \ref{assm:boundaryconnected}. The places where we used these two assumptions were:
\begin{enumerate}[label=(\arabic*)]
    \item\label{remove:postofullmeas} In the final step of the proof of Theorem \ref{thm:NE}, we used Assumption \ref{assm:connected} to promote from positive $\mu_{\Hc^1(\kappa)}$-measure to full $\mu_{\Hc^1(\kappa)}$-measure.
    \item\label{remove:surjections} In Lemma \ref{lemma:torussplittingcover}, we used Assumption \ref{assm:connected} to show that $\splittings \to \Hc^1(\kappa)$ was essentially surjective. Similarly, in Theorem \ref{thm:Phiisomorphism} connectedness was used to show $\Phi$ was an isomorphism (up to finite data and null sets).
    \item\label{remove:singlebdrysurf} In Lemma \ref{lemma:dehntwists}, we used Assumption \ref{assm:boundaryconnected} to choose a single boundary surface $Y_*$ which any torus splitting degenerates towards. This assumption was also used in Proposition \ref{prop:effcounting}, when we assume that the action of $\SL_2(\R)$ on $\Hc^1(\kappa')$ has a spectral gap.
\end{enumerate}
Assumption \ref{assm:connected} can be easily removed from \ref{remove:postofullmeas}: simply use ergodicity of the $\SL_2(\R)$-action on an individual component. The other two use cases require short case-by-case arguments.

\subsection{Use case \ref{remove:surjections}}

To remove Assumption \ref{assm:connected} in \ref{remove:surjections}, it suffices to produce a multiplicity-two torus splitting in a given component $\Cc \subseteq \Hc(\kappa)$, for some choice of type $(p,q)$. Indeed, if such a splitting exists, then defining
\begin{equation*}
    \widehat{\Cc}^1 = \left\{ (X,\sfrak) : X \in \Cc^1,\ \text{$\sfrak$ is a multiplicity-two $(p,q)$-torus splitting over $X$} \right\},
\end{equation*}
all intermediate results pass through, with precisely the same proofs, after substituting $\widehat{\Cc}^1$ in place of $\splittings$; this includes Lemma \ref{lemma:torussplittingcover} and Theorem \ref{thm:Phiisomorphism}. We show that these splittings exist in every component with the exception of $\Hc_{\odd}(2,2)$, using extensively results of \cite[Section 10]{EskMasZor}.

\begin{lemma}\label{lemma:torussplittingsexist}
    Suppose $\Cc \subseteq \Hc(\kappa)$ is a connected component of a positive-rel stratum. Then either $\Cc = \Hc_{\odd}(2,2)$, or $\Cc$ admits a multiplicity-two torus splitting.
\end{lemma}
\begin{proof}
    Suppose first that $\kappa \ne (g-1,g-1)$. By \cite{KonZor}, $\Hc(\kappa)$ is connected unless $\kappa$ has all even entries, in which case its components are determined by spin structure. By \cite[Lemma 10.1]{EskMasZor}, a torus splitting $X = T \#_\sfrak Y$ satisfies $\phi(X) = \phi(Y) + 1 \mod{2}$, since $\phi(T) = 1 \mod{2}$. Therefore, choosing $Y \in \Hc_{\even}(\kappa')$ (resp. $Y \in \Hc_{\odd}(\kappa')$) yields a torus splitting $X \in \Hc_{\odd}(\kappa)$ (resp. $\Hc_{\even}(\kappa)$). Note that if $\kappa' \ne (2)$, then $\Hc(\kappa')$ contains surfaces of both even and odd parity (when $\kappa' = (4)$, the even component coincides with the hyperelliptic component). Therefore, the only remaining case is when $\kappa' = (k_1+k_2-2,k_3,...,k_n) = (2)$, so that $n=2$ and $k_1 +k_2 = 4$. Since $k_1,k_2$ must be even, this forces $\kappa = (3-1,3-1)$, contradicting our assumption.

    Now, assume we are in the case $\Cc = \Hc_{\hyp}(g-1,g-1)$. By \cite[Formula 10.2]{EskMasZor}, torus splittings exist in abundance on a generic $X \in \Cc$. Alternatively, choose $Y \in \Hc_{\hyp}(2g-4)$, open along a slit reversed by the hyperelliptic involution, and take $X = T \#_\sfrak Y$. For $\Cc = \Hc_{\nonhyp}(g-1,g-1)$ with $g \ge 4$ even, \cite[Formula 10.4]{EskMasZor} once again produces an abundance of torus splittings on generic $X \in \Cc$.

    Finally, we treat the case $\Cc = \Hc_{\even}(g-1,g-1)$ or $\Cc = \Hc_{\odd}(g-1,g-1)$ with $g \ge 3$ odd. In this case, \cite[Formula 10.7]{EskMasZor} states that there exists a torus splitting $X \in \Cc$ if and only if there exists $Y \in \Hc(2g-4)$ of opposite parity to $\Cc$ and additionally not lying in the hyperelliptic component. For $g \ge 5$, the stratum $\Hc(2g-4)$ has both even and odd (non-hyperelliptic) components, and so such a surface $Y$ exists. On the other hand, when $g = 3$, $\Hc(2)$ is connected and hyperelliptic. Correspondingly, no torus splitting exists in $\Hc_{\odd}(2,2)$; see \cite[Example 10.11]{EskMasZor}.
\end{proof}

\subsection{Use case \ref{remove:singlebdrysurf}} To remove Assumption \ref{assm:boundaryconnected}, assume we are working in a fixed component $\Cc$. Let $\{\Dc\}$ be the set of connected components of $\Hc(\kappa')$ which can be realized as the surface $Y$ in a torus splitting $X = T \#_\sfrak Y$ for $X \in \Cc$. By Assumption \ref{assm:reldefs}, this family will be nonempty, and it will have at most three elements. For each $\Dc$, we choose a model surface $Y_{*,\Dc} \in \Dc^1$ as in Lemma \ref{lemma:KZ1cyl}; our choice of shrinking targets will then be a union over small neighborhoods of each model surface,
\begin{equation*}
    \Bc_h = \left\{ X \in (\widehat{\Cc}^1)_{ih,I_0} : g^{\log h}T \in B_{\epsilon_0h^2}(T_*),\ g^{\log h}Y \in \bigcup_{\Dc} B_{\epsilon_0h^2}(Y_{*,\Dc}) \right\}.
\end{equation*}
In Proposition \ref{prop:effcounting}, choose a bump function in a neighborhood of each $Y_{*,\Dc}$, and perform mean and variance calculations at each of these neighborhoods separately, using that $\SL_2(\R) \acts \Dc^1$ acts with spectral gap.

\subsection{The case $\Hc_{\odd}(2,2)$}

As stated in Lemma \ref{lemma:torussplittingsexist}, surfaces $X \in \Hc_{\odd}(2,2)$ never admit a (multiplicity two) torus splitting as defined in Section \ref{subsec:torussplitting}. On the other hand, \cite[Theorem 1.1]{Wei} specialized to $g = 3$ proves Theorem \ref{thm:NE} when $\Cc = \Hc_{\odd}(2,2)$. Here, we sketch an alternative proof using our methods.

Let $\Cc = \Hc_{\odd}(2,2)$. By \cite[Example 10.12]{EskMasZor}, a generic surface $X \in \Cc$ admits a \textit{multiplicity three torus splitting} $X = (\sfrak,T_1^\circ,T_2^\circ,T_3^\circ)$, where $\sfrak = \{\sigma_1,\sigma_2,\sigma_3\}$ are a full set of homologous saddle connections, and cutting $X$ along $\sfrak$ yields three slit tori $T_i^\circ$. One can show, analogously to the proof of Theorem \ref{thm:Phiisomorphism}, that (up to some finite data) there is a measurable $\SL_2(\R)$-equivariant isomorphism $\Phi \colon \widehat{\Cc}^1 \to \C \times \Delta^2 \times \Hc^1(0) \times \Hc^1(0) \times \Hc^1(0)$ given by
\begin{equation*}
    \Phi(X,\sfrak) = (\hol_X(\sfrak),\Area(T_1^\circ),\Area(T_2^\circ),\Area(T_3^\circ),T_1,T_2,T_3).
\end{equation*}
The conditional measures $\nu_h$ on the vertical slice of $\widehat{\Cc}^1$ with torus areas lying in some compact subset $I_0 \subseteq \Delta^2$ are of the shape
\begin{equation*}
    \dnu_h = Cab(1-a-b)\cdot (da\db)|_{I_0}\dmu_{\Hc^1(0)}^{\otimes 3}.
\end{equation*}
Taking target regions $\Bc_h$ to be of the form
\begin{equation*}
    \Bc_h = \left\{ (ih,a,b,c,T_1,T_2,T_3) : (a,b,c) \in I_0,\ g^{\log h}T_i \in B_{\epsilon_0h^2}(T_*) \right\},
\end{equation*}
the remainder of the proof of Theorem \ref{thm:NE} goes through in exactly the same way.

\begin{rmk}
    By considering higher-multiplicity splittings, it is possible to adapt this strategy to produce directions with more than two ergodic measures in higher genus. As an example, consider $\kappa = (g-1,g-1)$ for $g \ge 5$ odd. By \cite[Remark  10.13]{EskMasZor}, the maximum multiplicity $m_\Cc$ of a saddle connection joining the zeros is
\begin{equation*}
    m_\Cc = \left\{\begin{array}{cc}
        2, & \Cc = \Hc_{\hyp}(g-1,g-1) \\
        g-1, & \Cc = \Hc_{\even}(g-1,g-1) \\
        g, & \Cc = \Hc_{\odd}(g-1,g-1)
    \end{array}\right.
\end{equation*}
Then emulating the proof of Theorem \ref{thm:NE}, with boundary coordinates coming from cutting along an $m_\Cc$-multiplicity homology class, it is likely that one can produce a Hausdorff-dimension $\frac{1}{2}$ subset of $\S^1$ on which a generic surface in $\Cc$ has at least $m_\Cc$ ergodic measures. We note that when $\varphi_\theta^t$ is minimal, Katok \cite{Kat} showed that there are at most $g$ ergodic measures, and so this bound will be sharp for $\Cc = \Hc_{\odd}(g-1,g-1)$.

For another example, assuming $\kappa = (k_1,...,k_n)$ has non-increasing entries. Assume additionally that $\Hc(\kappa)$ is connected. Then surfaces in $\Hc(\kappa)$ generically admit a multiplicity $k_2+1$ splitting (obtained by taking a surface $Y_* \in \Hc(k_1-k_2,k_3,...,k_n)$, cutting a slit at the $k_1-k_2$ cone point, and then gluing in $k_2$ slit tori in cyclic order). Repeating the proof of Theorem \ref{thm:NE} for this splitting should produce $k_2+1$ distinct ergodic measures on generic surfaces in $X$.
\end{rmk}

\begin{que}
    For $2 \le r \le g$, let $\NE_r(X) \subseteq \S^1$ be the set of directions whose straight-line flow has exactly $r$ ergodic measures. What is $\dim_H \NE_r(X)$ generically? Is it always $\frac{1}{2}$?
\end{que}

\section{The absolute case}\label{sec:absstrata}

To deal with absolute strata, we require a significant modification to the proof strategy; indeed, the process of closing a zero is only well-defined in strata with multiple zeros, and so the shrinking targets $\Bc_h$ used in the proof of Theorem \ref{thm:NE} are not well-defined for $\Hc(2g-2)$. To deal with this, we will introduce a slightly different surgery involving cylinders. Note that the hyperelliptic case was already proven by Athreya-Chaika \cite{AthCha} in $\Hc(2)$ and by Chaika-Masur \cite{ChaMas} in general.\footnote{\cite{AthCha} and \cite{ChaMas} state their results only for $\NUE$, but their arguments are easily seen to produce $\frac{1}{2}$-dimensional lower bounds for $\NE$.} Thus, it suffices to treat the even and odd cases. We will continue to operate under Conventions \ref{conv:prong} and \ref{conv:parallel}.

\subsection{Non-hyperelliptic components}

Assume that $\Cc \subseteq \Hc(2g-2)$ is not hyperelliptic, so $g \ge 3$. A \textit{good splitting} on $X$ is a multiplicity-three splitting $\sfrak = (\sigma_1,\sigma_2,\sigma_3)$ consisting of three homologous saddle connections on $X$ so that the following holds.
\begin{enumerate}[label=(\alph*)]
    \item Cutting $X$ along $\sfrak$ yields three connected subsurfaces $T^\circ,Y^\circ,W$, each with boundary consisting of two saddle connections.
    \item $W$ is a cylinder in $X$, and $\del W = \sigma_1 \cup \sigma_2$.
    \item $T^\circ$ is a slit torus in $X$, and $\del T^\circ = \sigma_2 \cup \sigma_3$.
    \item $Y^\circ$ is obtained by cutting a genus $g-2$ surface $\Bar{Y} \in \Hc(p-1,q-1)$ for some $p+q = 2g-4$, with $\del Y^\circ = \sigma_3 \cup \sigma_1$. The slits $\sigma_1 = \sigma_3$ on $\Bar{Y}$ join zeros $P,Q$ of orders $p-1,q-1$ respectively. Closing the zeros along this common saddle connection and rescaling to unit-area yields a surface $Y \in \Hc^1(2g-6)$.
\end{enumerate}

\begin{figure}[H]
    \centering
    \YTWSlitFig{0.75}
    \caption{A good splitting in $\Hc_{\odd}(4)$.}
    \label{fig:goodsplitting}
\end{figure}

\begin{lemma}
    Suppose $X$ admits a good splitting. Then $X$ is not hyperelliptic. Moreover,
    \begin{equation*}
        \phi(X) = \phi(Y) +  p + 1 \mod{2}.
    \end{equation*}
    In particular, by varying $p,q$ we can ensure $X$ lands in either $\Hc_{\even}(2g-2)$ or $\Hc_{\odd}(2g-2)$ when $g \ge 4$, and in $\Hc_{\odd}(4)$ when $g=3$.
\end{lemma}
\begin{proof}
    The non-hyperellipticity of $X$ follows from \cite[Lemma 14.5]{EskMasZor}, and the formula for $\phi(X)$ from \cite[Lemma 14.2]{EskMasZor}.
\end{proof}

Let us define the space $\widehat{\Cc}^1$ over $\Cc^1$ of good splittings of some fixed type $(p,q)$ whose associated surfaces $Y$ obtained by closing zeros lie in a designated component $\Dc \subseteq \Hc(2g-6)$. The following is the absolute analogue of Lemma \ref{lemma:torussplittingcover}, and is proven analogously.

\begin{lemma}\label{lemma:toruscylcover}
    The natural map $\widehat{\Cc}^1 \to \Cc^1$ is a local isomorphism of period charts with open, dense, full measure. The fibers of this map are infinite discrete almost everywhere.
\end{lemma}

Once again, we can define a splitting map into a product space. Let $\Delta^2 \subseteq \R^3$ be the standard $2$-simplex
\begin{equation*}
    \Delta^2 = \{(a,b,c) \in \R^3 : 0 < a,b,c < 1,\, a+b+c = 1\}.
\end{equation*}
Consider the map
\begin{equation*}
    \Phi \colon \widehat{\Cc}^1 \to \C \times \R/\Z \times \Delta^2 \times \Hc^1(0) \times \Hc^1(2g-6)
\end{equation*}
given as follows. Suppose $(X,\sfrak) \in \widehat{\Cc}^1$ cuts out subsurfaces $T^\circ,Y^\circ,W$. The \textit{twist} $\tau(W) \in \R/\Z$ of the cylinder $W$ is given by
\begin{equation*}
    \tau(W) = \frac{\hol_X(\beta) \cdot z}{|z|^2} \mod{\Z},
\end{equation*}
where $\beta$ is any crossing curve of $W$, and $w \cdot z \in \R$ is the standard dot product on $\C = \R^2$. We then set
\begin{equation*}
    \Phi(X,\sfrak) = \biggl( z,\tau(W),\bigl(\Area(T^\circ),\Area(Y^\circ),\Area(W)\bigr), T,Y  \biggr).
\end{equation*}

\begin{thm}\label{thm:Phiisomorphismabs}
    The map $\Phi$ is, up to null sets, a global uniformly finite-to-one map. The pushforward of the Lebesgue measure $\widehat{\mu}$ on $\widehat{\Cc}^1$ is given in product coordinates, up to normalization, by
    \begin{equation*}
        \Phi_*\widehat{\mu} = d^2z\dtau\,  ab^{2g-5}\da\db\dmu_{\Hc^1(0)}\dmu_{\Dc^1},
    \end{equation*}
    where $\Dc \subseteq \Hc(2g-6)$ is the appropriate boundary component.
\end{thm}
\begin{proof}
    The proof is the same as that of \ref{thm:Phiisomorphism}, using the local formula \cite[Section 13.1]{EskMasZor}. Note that, while the twist factor $\R/\Z$ does not inherit a natural $\SL_2(\R)$, the product $\C \times \R/\Z \times \Delta_h$ does, and moreover $u_s$ acts on $\{ih\} \times \R/\Z \times \Delta_h$.
\end{proof}

Note that the map $\Phi$ is no longer equivariant on each of the individual factors, since $\SL_2(\R)$ does not act naturally on the twist parameters. Nonetheless, if $z = ih$ is vertical, the horocycle flow $u_s$ does act equivariantly on $\C \times \R/\Z \times \Delta^2$ with respect to the splitting map $\Phi$ (acting by a rotation by $s\Area(W)h^{-2}$ on the $\R/\Z$-factor). If we set $\Delta_h = \{(a,b,c) \in \Delta^2 : a \in [1/4,3/4], c \in [2^{-1}h^2,2h^2]\}$, then the conditional measures
\begin{equation*}
    \nu_h = C_h \ind_{\Delta_h}(a,b,c)ab^{2g-5}\da\db\dtau\dmu_{\Hc^1(0)}\dmu_{\Dc^1},
\end{equation*}
normalized to have mass 1, are $u_s$-invariant. Set
\begin{equation*}
    (\widehat{\Cc}^1)_{ih,I_0} = \left\{ (ih,\tau,a,b,c,T,Y) : a \in I_0 \right\}.
\end{equation*}

Fix $T_*$ as in Section \ref{sec:shrinkingtargets}, and for each of the (at most) three components $\Dc \subseteq \Hc(2g-6)$, choose a rectangular one-cylinder surface $Y_{*,\Dc} \in \Dc^1$, which we assume to have horizontal length $10^{-2}$. We define for $0 < \epsilon_0 \ll_{Y_{*}} 1$ and $0 < h \ll_{Y_*} 1$ the shrinking targets $\Bc_{h}^{\absolute} \subseteq (\widehat{\Cc}^1)_{ih,I_0}$ given by
\begin{equation*}
    \Bc_{h}^{\absolute} = \left\{ (ih,\tau,a,b,c,T,Y) : \substack{(a,b,c) \in \Delta_h, \quad \dist_{\R/\Z}\left(\tau, \frac{c-h^2}{100\sqrt{a}h^2} \right) < \epsilon_0, \\  g^{\log h}T \in B_{\epsilon_0h^2}(T_*), \quad g^{\log h}Y \in \bigcup_{\Dc} B_{\epsilon_0h^2}(Y_{*,\Dc})} \right\}.
\end{equation*}
The following is the absolute analogue of Lemma \ref{lemma:dehntwists}.

\begin{lemma}\label{lemma:dehntwistsabs}
    Assume $0 < \epsilon_0 \ll_{Y_*} 1$ and $0 < h \ll_{Y_*,\epsilon_0} 1$. Suppose $(X,\sfrak) \in \Bc_{h}^{\absolute}$. Let $\beta$ be the crossing curve of $W$ for which $\hol_X(\beta) = ch^{-1} + ih\Tilde{\tau}$, where $\Tilde{\tau} \in \R$ is the lift of $\tau$ satisfying $|\Tilde{\tau} - \frac{c-h^2}{100\sqrt{a}h^2}| < \epsilon_0$. Then there exists an embedded annulus $A \subseteq X$ defined in developing coordinates by
    \begin{equation*}
        f(x) < y < f(x) + h, \quad \quad f(x+\ell) = f(x) + w_0,
    \end{equation*}
    where $f$ is piecewise linear and $10h < \ell \lesssim h$. The vertical cross-sections of $A$ are given by translations of the slits $\sfrak$. Let $\gamma$ be the core curve of $A$, with $\hol_X(\gamma) = \ell + iw_0$. Then the Dehn twists $\sigma_j' = \sigma_j + \gamma$ lie entirely in $A$, and $\sfrak' = \sfrak+\gamma$ is a good splitting for $X$. The associated slit torus $T'^\circ$ satisfies
    \begin{equation*}
        \Area(T^\circ \Delta T'^\circ) \le \Area(A) \lesssim_{Y_*} h^2.
    \end{equation*}
    We have $\hol_X(\sfrak') = \ell + iw$, where $w = h+w_0$, and $0 < w/\ell < 1/4$. If $W'$ is the cylinder associated to $(X,\sfrak')$, then $\Area(W') \in [0.9h^2,1.1h^2]$.
\end{lemma}
\begin{proof}
    For the most part, the proof is the exact same as that of Lemma \ref{lemma:dehntwists}. The notable difference is in additionally controlling the area of the new cylinder $W' \subseteq X$, and guaranteeing that $\sfrak' \subseteq A$ with an additional cylinder. Let $\beta$ be the crossing curve corresponding to the bottom side of $W$ in its developed parallelogram. We have
    \begin{align*}
        \Area(W') = \bigl| \hol_{X^h}(\sfrak') \wedge (\hol_{X^h}(\beta)) \bigr| &= \bigl| c+cw_0h^{-1} - \ell h \Tilde{\tau} \bigr|.
    \end{align*}
    We require much finer estimates on $\ell,w_0$. Note that $\ell h^{-1}$ is precisely the horizontal displacement running along the developed annulus $A$; by our choice of horizontal lengths of $T_*,Y_*$, we thus have $\ell h^{-1} = 100a^{1/2} + vb^{1/2} + ch^{-2} + O(\epsilon_0h^2)$ for some $0 < |v| < 10^{-2}+O(\epsilon_0h^2)$ (since $Y_*$ has horizontal length $10^{-2}$). Similarly, $w_0h$ is the vertical displacement along the annulus $A$, and so $w_0h = \Tilde{\tau}h^2 + O(\epsilon_0h^2)$. Thus
    \begin{align*}
        c+cw_0h^{-1}-\ell h\Tilde{\tau} &= c + c\Tilde{\tau} - h^2(100a^{1/2}+vb^{1/2}+ch^{-2} +O(\epsilon_0h^2))\Tilde{\tau} +O(\epsilon_0h^2) \\
        &=c - (100a^{1/2}+vb^{1/2})\frac{c-h^2}{100a^{1/2}} + O(\epsilon_0h^2).
    \end{align*}
    In particular, we have
    \begin{equation*}
        |\Area(W') - h^2| \le 10^{-2}h^2 + O(\epsilon_0h^2),
    \end{equation*}
    as desired.

    We must also check that $\sfrak' \subseteq A$. In this case, the presence of the cylinder $W$ complicates the situation, and we must additionally verify that the slope of $\sfrak'$ is greater than that of the cylinder (which is not necessarily $O(\epsilon_0)$). To see this, we note that the slope of $\beta$ is
    \begin{equation*}
        \Tilde{\tau}\cdot \frac{h^2}{c} = \frac{1}{100\sqrt{a}}-\frac{h^2}{100\sqrt{a}c} + O(\epsilon_0),
    \end{equation*}
    whereas
    \begin{equation*}
        \frac{w}{\ell} = \frac{1+\Tilde{\tau}+O(\epsilon_0)}{100a^{1/2} + vb^{1/2}+ch^{-2}+O(\epsilon_0)}.
    \end{equation*}
    In particular, we have the inequalities
    \begin{equation*}
        \Tilde{\tau}\cdot \frac{h^2}{c} \le \frac{1}{200\sqrt{a}} + O(\epsilon_0) \quad \mathrm{and} \quad \frac{w}{\ell} \ge \frac{49/50}{100\sqrt{a}+(2+10^{-2})}+O(\epsilon_0),
    \end{equation*}
    and one can check that this implies $\frac{w}{\ell} > \frac{\Tilde{\tau}h^2}{c}$ uniformly for $a \in [1/4,3/4]$, as desired.
\end{proof}

\begin{figure}
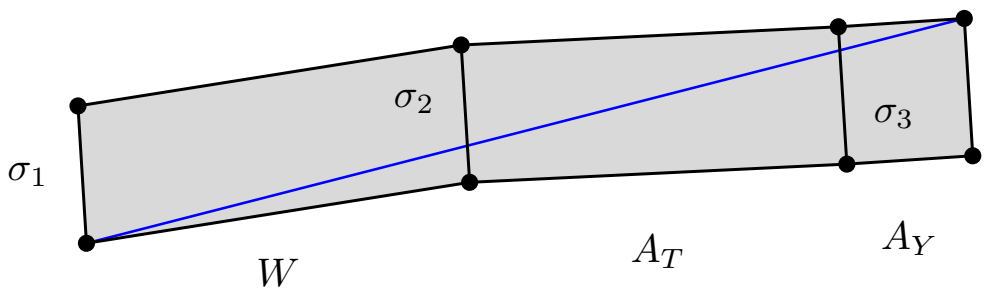

    \centering
    \YTWStripFig{0.75}
    \caption{The Dehn twist of $\sfrak$ about the annulus $A_X = W \cup A_T \cup A_Y$.}
    \label{fig:absolutetwist}
\end{figure}

Next, we prove the absolute analogues of Propositions \ref{prop:effcounting} and Lemma \ref{lemma:transfermeasest}. Let us define the counting function
\begin{equation*}
    N_{h,R}^{\absolute}(X,\sfrak) = \left| \left\{s \in [R,2R] \cap \Z : (u_sX,\sfrak) \in \Bc_{h}^{\absolute} \right\} \right|.
\end{equation*}
In the absolute case, our counting arguments are slightly complicated by the rotational factor coming from the horocycle flow on the twist parameter.

\begin{prop}\label{prop:effcountingabs}
    There exists some $0 < \lambda \ll 1$ so that the following holds. For all $0 < h \ll_{Y_*,\epsilon} 1$ and all $R \ge 1$, there exists an $\Ec_{h,R} \subseteq (\widehat{\Cc}^1)_{ih,I_0}$ satisfying
    \begin{enumerate}[label=(\roman*)]
        \item $\nu_h(\Ec_{h,R}) \lesssim h^{-O(1)}R^{-\lambda}$, and;
        \item For $(X,\sfrak) \in (\widehat{\Cc}^1)_{ih,I_0} \setminus \Ec_{h,R}$,
        \begin{equation*}
            N_{h,R}^{\absolute}(X,\sfrak) \gtrsim h^{O(1)}R.
        \end{equation*}
    \end{enumerate}
\end{prop}
\begin{proof}
    Suppose $(X,\sfrak) \in (\widehat{\Cc}^1)_{ih,I_0}$. If $W \subseteq X$ is the cylinder associated to the splitting $\sfrak$, we have
    \begin{equation*}
        \tau(u_sW) = \tau(W) + sch^{-2} \mod{\Z}.
    \end{equation*}
    Let $J_{h,a,b,\epsilon_0} \subseteq \R/\Z$ denote the arc
    \begin{equation*}
        J_{h,a,b,\epsilon_0} = \biggl\{ \tau \in \R/\Z : \dist_{\R/\Z}\bigl(\tau, \frac{c-h^2}{100\sqrt{a}h^2} \bigr) < \epsilon_0 \biggr\}.
    \end{equation*}
    Let $\eta$ be a bump function on $\{(a,b,c) \times J_{h,a,b,\epsilon_0} : (a,b,c) \in \Delta_h\}$, given by translating a bump function on $\R/\Z$ along $\Delta_h$. Maintain $\chi,\psi$ as in the proof of Proposition \ref{prop:effcounting} in the disconnected case, and define
    \begin{equation*}
        \Psi(X,\sfrak) = \sum_{s \in [R,2R] \cap \Z} u_s\eta \cdot u_s\psi.
    \end{equation*}
    Then clearly $N_{h,R}^{\absolute}(X,\sfrak) \gtrsim \Psi(X,\sfrak)$. Moreover, we have analogously to Lemma \ref{lemma:lotsofsaddlesinmean},
    \begin{equation*}
        \E\Psi \asymp_{Y_*,\epsilon_0} h^{O(1)}R,
    \end{equation*}
    since $|J_{h,a,b,\epsilon_0}| = 2\epsilon_0$ and $\nu_h$ is $u_s$-invariant. Again Chebyshev's inequality implies
    \begin{equation*}
        \P(N_{h,R}^{\absolute} \gtrsim_{Y_*,\epsilon_0}h^{O(1)}R) \ge 1- C_{Y_*,\epsilon_0}h^{-O(1)}R^{-2}\Var(\Psi).
    \end{equation*}
    Now, we compute
    \begin{align*}
        \Var(\Psi) &= \int_{(\widehat{\Cc}^1)_{ih,I_0}} \left| \sum_{\substack{s \in [R,2R]\cap \Z}} \bigl[u_s\eta \cdot u_s\psi - \Bar{\eta}\Bar{\psi}\bigr] \right|^2 \dnu_h \\
        &= \sum_{\substack{s,t} \in [R,2R] \cap \Z} \inner{u_s\eta \cdot u_s\psi - \Bar{\eta}\Bar{\psi}}{u_t\eta \cdot u_t\psi - \Bar{\eta}\Bar{\psi}} \\
        &= \sum_{\substack{s,t} \in [R,2R] \cap \Z} \inner{u_{s-t}\eta \cdot u_{s-t}\psi}{\eta\psi - \Bar{\eta}\Bar{\psi}}.
    \end{align*}
    Once again, we decompose into pieces
    \begin{equation*}
        \eta \psi - \Bar{\eta}\Bar{\psi} = \eta(\psi - \Bar{\psi}) + \Bar{\psi}(\eta-\Bar{\eta}).
    \end{equation*}
    Thus,
    \begin{equation*}
        |\Var(\Psi)| \le \left[\sum_{s,t} \bigl|\inner{u_{s-t}\eta \cdot u_{s-t}\psi}{\eta(\psi- \Bar{\psi})}\bigr|\right] + \left|\sum_{s,t} \inner{u_{s-t}\eta \cdot u_{s-t}\psi}{\Bar{\psi}(\eta- \Bar{\eta})}\right|.
    \end{equation*}
    The first sum is size $\lesssim h^{-O(1)}R^{2-\lambda}$ by \eqref{eq:powersaving}, so we treat the second sum. Expanding out the integral, we see that
    \begin{equation*}
        \inner{u_{s-t}\eta \cdot u_{s-t}\psi}{\Bar{\psi}(\eta- \Bar{\eta})} =  C_h\Bar{\psi}^2\int_{\R/\Z}\int_{\Delta_h} \bigl[u_{s-t}\eta(\eta - \Bar{\eta})\bigr]ab^{2g-5}\da\db\dtau
    \end{equation*}
    Let us define the integrals
    \begin{equation*}
        I_{a,b}(s,t) = \int_{\R/\Z} \eta(a,b,\tau - (s-t)ch^{-2})\biggl[\eta(a,b,\tau) - \int_{\R/\Z} \eta(a,b,y)\dy \biggr] \dtau.
    \end{equation*}
    If we let $f_{a,b}(\tau) = \eta(a,b,\tau)$, viewed only as a function on $\R/\Z$, and apply Parseval,
    \begin{equation*}
        I_{a,b}(s,t) = \sum_{k \ne 0} e^{2\pi i (s-t)ch^{-2}k}|\hat{f}_{a,b}(k)|^2.
    \end{equation*}
    Summing in $s,t$ and reorganizing,
    \begin{align*}
        \sum_{s,t} I_{a,b}(s,t) &= \sum_{k \ne 0} |\hat{f}_{a,b}(k)|^2 \left| \sum_{s \in [R,2R] \cap \Z} e^{2\pi i ch^{-2}ks} \right|^2 \\
        &\lesssim \sum_{k \ne 0} |\hat{f}_{a,b}(k)|^2 \min \left( R^2,\, \frac{1}{\dist^2(ch^{-2}k,\Z)} \right).
    \end{align*}
    Since $f \in C^\infty$, and since $\Delta_h$ is compact of size polynomial in $h$, we have a uniform decay estimate
    \begin{equation*}
        |\hat{f}_{a,b}(k)| \lesssim h^{O(1)}k^{-1}.
    \end{equation*}
    Moreover $ch^{-2} \in [1/2,2]$ is distributed with a density uniformly bounded in $a,h$. Thus
    \begin{equation*}
        \int_{\Delta_h}\sum_{k \ne 0} |\hat{f}_{a,b}(k)|^2 \min \left( R^2,\, \frac{1}{\dist^2(ch^{-2}k,\Z)} \right) \lesssim h^{O(1)}\sum_{k \ne 0}k^{-2} \int_0^1 \min\bigl(R^2, \frac{1}{\dist^2(kr,\Z)}\bigr)\dr.
    \end{equation*}
    Split into major and minor arcs
    \begin{equation*}
        \Mfrak = \{ r \in [0,1] : \dist(kr,\Z) \ge R^{-1/2}\}, \quad \quad \mfrak = \{ r \in [0,1] : \dist(kr,\Z) \le R^{-1/2}\}.
    \end{equation*}
    On the major arcs $\Mfrak$, the integrand is $\le R$, whereas the minor arc $\mfrak$ is of measure $|\mfrak| \lesssim R^{-1/2}$, and so $\int_\mfrak R^2\dr \lesssim R^{3/2}$. In total, we see
    \begin{equation*}
        \left|\sum_{s,t} \inner{u_{s-t}\eta \cdot u_{s-t}\psi}{\Bar{\psi}(\eta- \Bar{\eta})}\right| \lesssim h^{-O(1)}(R +R^{3/2}) \lesssim h^{-O(1)}R^{2-\lambda},
    \end{equation*}
    which completes the proof.
\end{proof}

\begin{rmk}
    The additional difficulty in Lemma \ref{lemma:dehntwistsabs} and Proposition \ref{prop:effcountingabs} comes from precisely controlling the area of the cylinder under a deformation. Without any restrictions on the twist parameter $\tau(W)$, there is no guarantee that the cylinder area on the Dehn-twisted surface will lie in $[2^{-1}h'^2,2h'^2]$ (indeed, the area can even increase), and so we need to carefully arrange the twist parameters so as to guarantee this. One can view Proposition \ref{prop:effcountingabs} as a mixing estimate for skew products of circle rotations over a mixing base.
\end{rmk}

Given $(X,\sfrak) \in \Bc_{h}^{\absolute}$ define a transfer operator $\widehat{T}_{h,h'}$ mapping to $(\widehat{\Cc}^1)_{ih',[1/8,7/8]}$ defined exactly as in \eqref{eq:thatdef}, and additionally recording the area degeneration $c' \in [2^{-1}h'^2,2h'^2]$. Repeating verbatim the proof of Lemma \ref{lemma:transfermeasest} (while being slightly more careful with the relationship between $h'$ and $h$ due to the small error introduced by Lemma \ref{lemma:dehntwistsabs}) yields the following.

\begin{lemma}\label{lemma:transfermeasestabs}
    For $0 < h \ll_{Y_*,\epsilon_0} 1$ and $3h/4 < h' < h$, we have
    \begin{equation*}
        (\widehat{T}_{h,h'})_*(\ind_{\Bc_{h}^{\absolute}}\nu_{h}) \lesssim_{Y_*,\epsilon_0} h^{-O(1)}\nu_{ih',[1/8,7/8]}.
    \end{equation*}
\end{lemma}

From here, the proof of Theorem \ref{thm:NE} follows exactly as in Sections \ref{sec:induction} and \ref{sec:concluding}, with Proposition \ref{prop:effcountingabs} and Lemma \ref{lemma:transfermeasestabs} in place of Proposition \ref{prop:effcounting} and Lemma \ref{lemma:transfermeasest} respectively. The proofs of Corollaries \ref{cor:NUEDiv} and \ref{cor:slicing} are also identical.

\section{Interval exchange transformations}\label{sec:IET}

In this section, we deduce Theorem \ref{thm:IET} and Corollary \ref{cor:IETtypeW} from Theorem \ref{thm:NE}. This deduction is well-known, and already implicit in \cite{MasSmi}, \cite{AthCha}, \cite{ChaMas}. For a more detailed introduction to interval exchange transformations, see e.g. the survey \cite{Yoc}.

A \textit{$d$-interval exchange transformation} (hereafter $d$-IET) is a pair $(\pi,\lambda)$, where $\pi \in \Sym_d$ is the \textit{combinatorial data} and $\lambda \in \R_+^d$ is the \textit{length data}. Each $d$-IET $(\pi,\lambda)$ determines a transformation $T = T_{\pi,\lambda}$ on an interval as follows. Let $\lambda_* = \sum_j \lambda_j$, and for each $1 \le j \le d$ let $I_j = [\sum_{k=1}^{j-1} \lambda_k,\sum_{k=1}^j \lambda_k)$. Then $T_{\pi,\lambda} \colon [0,\lambda_*) \to [0,\lambda_*)$ is defined by cutting up $I_* = \bigcup_j I_j$ and rearranging according to the permutation $\pi$. That is, if $x \in I_j$, then
\begin{equation*}
    T_{\pi,\lambda}(x) = x - \sum_{k < j} \lambda_k + \sum_{\pi(k') < \pi(j)} \lambda_{k'}.
\end{equation*}
Note that $T_{\pi,\lambda}$ will always preserve the Lebesgue measure on $[0,\lambda_*)$. We will view the combinatorial data $\pi$ as being fixed, so that the space of $d$-IETs is identified with the positive orthant $\R_+^d$. We say $\lambda \in \R_+^d$ is \textit{ergodic} if its associated interval map $T_{\pi,\lambda}$ is ergodic for the Lebesgue measure.

The combinatorial data $\pi$ is \textit{irreducible} (or \textit{admissible}) if $\pi$ does not preserve $\{1,...,k\}$ for any $1 \le k < d$. Note that if $\pi$ is not irreducible, then $T_{\pi,\lambda}$ decomposes as a disjoint union of (at least) two sub-IETs, and hence will never be ergodic. Therefore, we will now assume that $\pi$ is irreducible.

Let $\Theta_\pi \subseteq \R^d$ be the open convex cone defined by
\begin{equation*}
    \Theta_\pi = \left\{ \tau \in \R^d : \text{for each $1 \le j \le d-1$, we have $\sum_{k \le j} \tau_k > 0$ and $\sum_{\pi(k) \le j} \tau_k < 0$} \right\}.
\end{equation*}
Given $(\lambda,\tau) \in \R_+^d \times \Theta_\pi$, there is a canonical construction of a translation surface $X = X_\pi(\lambda,\tau)$ in some fixed component $\Cc$ of a stratum $\Hc(\kappa)$, called the \textit{zippered rectangles construction}, due to Veech \cite{Vee1}. This produces a \textit{suspension map}
\begin{equation*}
    i_\pi \colon \R_+^d \times \Theta_\pi \to \Cc, \quad \quad (\lambda,\tau) \mapsto X_\pi(\lambda,\tau).
\end{equation*}
The \textit{suspension genus} of $\pi$ is the genus of surfaces in $\Cc$. We list properties of this construction, all due originally to Veech (for details on the construction, see \cite{Yoc}).

\begin{thm}[\cite{Vee1}]\label{thm:Veechzippered}
    The map $i_\pi$ is an affine local homeomorphism onto its image, and the complement of $i_\pi(\R_+^d \times \Theta_\pi) \subseteq \Cc$ is (Hausdorff) codimension 1. The transformation $T_{\pi,\lambda}$ is ergodic if and only if $X_\pi(\lambda,\tau)$ has ergodic vertical flow for some (equiv. for any) choice of $\tau \in \Theta_\pi$.
\end{thm}

We are now in place to prove Theorem \ref{thm:IET}.

\begin{proof}[Proof of Theorem \ref{thm:IET}]
    Fix $\pi \in \Sym_d$ which is irreducible and of suspension genus $g \ge 2$. Working locally, we can choose a small neighborhood $V \subseteq \Cc$ so that $i_\pi$ endows $V$ with product coordinates $V = U_1 \times U_2$ with $U_1 \subseteq \R_+^d$ and $U_2 \subseteq \Theta_\pi$. Let $\NE(U_1)$ denote the set of nonergodic IETs in $U_1$. By the well-known inequality $\dim_H(U_1 \times U_2) \le \dim_H(U_1) + \dim_B(U_2)$, with $\dim_B$ being the box-counting dimension,
    \begin{equation*}
        \dim_H\NE(U_1) \ge \dim_H(\NE(U_1) \times U_2) - \dim_B U_2 = \dim_H \NE(V) - d.
    \end{equation*}
    By Corollary \ref{cor:slicinggeneral}, we know $\dim_H \NE(V) = 2d-\frac{1}{2}$, and so $\dim(\NE(U_1)) \ge d-\frac{1}{2}$, as desired.
\end{proof}

\begin{rmk}
    Note that if $\pi$ has suspension genus $1$, then $T_{\pi,\lambda}$ will be conjugate to the first return map of a translation flow on $\T^2$, hence either periodic or uniquely ergodic. Therefore, the assumptions on $\pi$ of Theorem \ref{thm:IET} cannot be removed.
\end{rmk}

\subsection{Type W permutations}

Given a permutation $\pi \in \Sym_d$, define a sequence $(a_p)_{p=0}^l$ of natural numbers as follows. Set $a_0 = 1$. If $a_{p-1} \in \{\pi^{-1}(1),d+1\}$, set $l = p-1$ and stop. Otherwise, let $a_p = \pi^{-1}(\pi(a_{p-1})-1)+1$. The permutation $\pi$ is of \textit{type W} if $a_l = \pi^{-1}(1)$. Using work of Boshernitzan-Nogueira \cite{BosNog}, Al-Saqban-Apisa-Erchenko-Khalil-Mirzadeh-Uyanik \cite{ASAEKMU} proved the following dimension bound for non-weakly mixing type W IETs.

\begin{thm}[\cite{ASAEKMU}, Corollary 1.9]\label{thm:ASAEKMU}
   Suppose $\pi$ is an irreducible type W permutation. Then the Hausdorff codimension of non-weakly mixing IETs with permutation $\pi$ is at least $\frac{1}{2}$.
\end{thm}

Combined with Theorem \ref{thm:IET}, we show that this bound is sharp for every type W IET.

\begin{cor}\label{cor:IETtypeW}
    Let $\pi$ be an irreducible type W permutation of suspension genus $g \ge 2$. The set of non-weakly mixing interval exchange transformations with permutation $\pi$ has Hausdorff codimension $\frac{1}{2}$.
\end{cor}
\begin{proof}[Proof of Corollary \ref{cor:IETtypeW}]
    By Theorem \ref{thm:ASAEKMU}, the codimension of non-weakly mixing IETs is at least $\frac{1}{2}$. Conversely, any nonergodic IET is trivially non-weakly mixing, and so Theorem \ref{thm:IET} implies this dimension bound is sharp.
\end{proof}

\appendix

\section{Exceptional surfaces and affine subvarieties}\label{sec:exceptional}

In this appendix, we consider the set of nonergodic directions for surfaces which are not Masur-Veech generic. Our primary goal is to establish the following two theorems, limiting the extent to which Theorem \ref{thm:NE} can hold pointwise.

\begin{thm}\label{thm:exceptional}
    In any component $\Cc$, there exists a residual subset $\Zc \subseteq \Cc$ so that
    \begin{equation}\label{eq:exceptional}
        \dim_H \NE(X) = 0
    \end{equation}
    for all $X \in \Zc$. In particular, there exist surfaces $X \in \Cc$ with dense $\GL_2^+(\R)$-orbit which satisfy \eqref{eq:exceptional}, and so $\dim_H \NE(X)$ is not determined by the orbit-closure of $X$. Moreover, one may assume $\Zc \subseteq \Cc$ is the $\R_+$-cone over a $G_\delta$-subset of the unit-area locus $\Cc^1 \subseteq \Cc$.
\end{thm}

\begin{thm}\label{thm:interestingAIS}
    Let $\kbf$ be the trace field of a Veech curve. Then for each $s \in \N$, there exists a rank-1, rel-$s$ affine subvariety $\Ec$ with field of definition $\kbf$ for which $\Div(X)$ is countable for every $X \in \Ec$. In particular, Theorem \ref{thm:NE} cannot hold for arbitrary non-Veech subvarieties.
\end{thm}

\subsection{A residual set of counterexamples}

We begin with the proof of Theorem \ref{thm:exceptional}. Our strategy is similar to Boshernitzan's argument in the Appendix of \cite{Che}, and was suggested by Chaika-Masur in \cite{ChaMas}. To start, let us identify $\S^1 = \R/2\pi \Z$, and consider the subset $\Gs \subseteq \Cc \times \S^1$ given by
\begin{equation*}
    \Gs = \left\{ (X,\theta) \in \Cc \times \S^1 : \text{$\varphi_\theta^t$ is ergodic on $X$} \right\}.
\end{equation*}
Our first goal is to establish the following topological lemma.

\begin{lemma}\label{lemma:EsGdelta}
    The set $\Gs$ is $G_\delta$.
\end{lemma}
\begin{proof}
    Let $\Lip_1(X)$ denote the space of $1$-Lipschitz functions on $X$, and let $\dA_X$ be the area measure on $X$. Given $\epsilon > 0$, let us define the set $\Gs_\epsilon \subseteq \Cc \times \S^1$ to be the subset of pairs $(X,\theta)$ so that there exists some $T \gg_{X,\theta,\epsilon} 1$ for which
    \begin{equation*}
        \left|\int_X \left| \frac{1}{T}\int_0^{T} f(\varphi_\theta^tp)\dt - \frac{1}{\Area(X)}\int_X f \dA_X \right|\dA_X(p)\right| < \epsilon
    \end{equation*}
    simultaneously for all $f \in \Lip_1(X)$. It is straightforward to verify (see e.g. \cite[Section 7]{ChaFor}) that the set $\Gs_\epsilon$ of $\epsilon$-almost ergodic pairs $(X,\theta)$ is open. On the other hand, the Birkhoff ergodic theorem guarantees that the limit
    \begin{equation}\label{eq:Birkhofflimit}
        \lim_{T \to \infty} \int_X \left| \frac{1}{T}\int_0^{T} f(\varphi_\theta^tp)\dt - \frac{1}{\Area(X)}\int_X f \dA_X \right|\dA_X(p)
    \end{equation}
    always exists, and is zero for every $f$ precisely when $\varphi_\theta^t$ is ergodic. Therefore $\Gs = \bigcap_k \Gs_{1/k}$ is $G_\delta$.
\end{proof}

\begin{rmk}
    Lemma \ref{lemma:EsGdelta} follows from a general result of Berk-Fr\k{a}czek-de la Rue on $G_\delta$ properties of flows on surfaces (\cite[Proposition 7.2]{BerFraDLR}).
\end{rmk}

Now, choose any $G_\delta$ subset $L \subseteq \S^1$ of Hausdorff dimension zero and containing all angles of vectors in $\Z^2$ (such sets are easily shown to exist). Also set $\Ns = (\Cc \times \S^1) \setminus \Gs$: then $\Ns$ is $F_\sigma$. We will use the following topological lemma, which is a specialization of \cite[Lemma A.1]{Che}.

\begin{lemma}\label{lemma:Bostechnical}
    Define the sets
    \begin{equation*}
        \Ns_X = \{ \theta \in \S^1 : (X,\theta) \in \Ns \} \quad \mathrm{and} \quad \Zc = \{X \in \Cc : \Ns_X \subseteq L\}.
    \end{equation*}
    Then if $\Zc \subseteq \Cc$ is dense, it is residual.
\end{lemma}
\begin{proof}
    This is exactly \cite[Lemma A.1]{Che} with $K = \S^1$, $P = \Cc$, $H = \Ns$, $\Zc = P_0$.
\end{proof}

\begin{proof}[Proof of Theorem \ref{thm:exceptional}]
    Note that if $X \in \Zc$, with $\Zc$ as in Lemma \ref{lemma:Bostechnical}, then $\dim_H \NE(X) = 0$. Therefore, to complete the proof it suffices to show $\Zc$ is dense. Consider the set $\Cc_\Q \subseteq \Cc$ given by
    \begin{equation*}
        \Cc_\Q = \left\{ X \in \Cc : \hol_X(\gamma) \in \Q + i\Q\ \text{for all $\gamma \in \SC_X$} \right\}.
    \end{equation*}
    Then $\Cc_\Q$ is clearly dense. Moreover, every surface in $\Cc_\Q$ is square-tiled, hence Veech. By the Veech dichotomy \cite{Vee}, the flow $\varphi_\theta^t$ on $X$ is either uniquely ergodic or periodic, with periodicity occurring if and only if there is a saddle connection in direction $\theta$. Our choice of $L$ guarantees that all saddle connections on $X$ have angles lying in it, and so in fact $\Zc \supseteq \Cc_\Q$, completing the proof.
\end{proof}

\subsection{Affine subvarieties}

An \textit{affine subvariety} $\Lc \subseteq \Hc$ is a smooth sub-orbifold cut out by $\R$-linear equations in local period coordinates. By work of Eskin-Mirzakhani \cite{EskMir} and Eskin-Mirzakhani-Mohammadi \cite{EskMirMoh}, every $\GL_2^+(\R)$-orbit closure in $\Omega \Mc_g$ is an affine subvariety. 

Affine subvarieties are naturally endowed with various algebraic invariants, including their \textit{rank} and \textit{rel} dimensions $\rk \Lc,\rel \Lc$, as well as a \textit{field of definition} $\kbf(\Lc)$, which is always a totally real number field of degree at most the genus; see Wright \cite{Wri1} for details on these invariants. We say $\Lc$ is \textit{arithmetic} if $\kbf(\Lc) = \Q$, and \textit{nonarithmetic} otherwise. If $\Vc = \SL_2(\R)/\Gamma$ is a Veech curve, then $\kbf(\Vc) = \Q(\tr \Gamma)$ is the associated trace field; in this case we say a Veech surface $X \in \Vc$ is arithmetic if $\kbf(\Vc) = \Q$, and nonarithmetic otherwise.

The proof of Theorem \ref{thm:exceptional} in fact shows the following stronger statement.

\begin{thm}\label{thm:AISexceptional}
    Suppose $\Lc \subseteq \Hc$ is an arithmetic affine subvariety. Then there is a residual subset $\Zc \subseteq \Lc$ for which $\dim_H \NE(X) = 0$ for all $X \in \Zc$.
\end{thm}
\begin{proof}
    The only place where we used that $\Cc$ was a full component in the proof of Theorem \ref{thm:exceptional} was when we required that $\Cc_\Q \subseteq \Cc$ was dense. It is well-known that square-tiled surfaces are dense in any arithmetic affine subvariety, after which the rest of the proof goes through analogously.
\end{proof}

We note that Theorem \ref{thm:AISexceptional} is the maximal level of generality at which our methods apply in view of the following lemma. The proof uses extensively results of Eskin-Filip-Wright \cite{EskFilWri}, and was communicated to the author by Paul Apisa.

\begin{lemma}\label{lemma:arithmeticconverse}
    Suppose $\Lc$ is a non-Veech subvariety containing a dense set of Veech surfaces. Then $\Lc$ is arithmetic.
\end{lemma}
\begin{proof}
    Let $(\Vc_n)_{n \in \N}$ be a sequence of Veech curves whose union is dense in $\Lc$. By \cite{EskMir}, \cite{EskMirMoh}, up to passing to a subsequence we may assume that the individual curves $\Vc_n$ become dense in $\Lc$. By \cite[Theorem 1.5]{EskFilWri}, for sufficiently large $n$ the \textit{algebraic hulls} $T\Lc$ and its Galois conjugates agree with their restrictions to $\Vc_n$. By \cite[Lemma 6.1]{EskFilWri}, this implies either that $\Lc$ is rank-2 arithmetic, or that $\Vc_n$ is arithmetic. But $\kbf(\Lc') \supseteq \kbf(\Lc)$ whenever $\Lc' \subseteq \Lc$ are affine subvarieties by \cite[Theorem 1.1]{Wri1}.
\end{proof}

In fact, Theorem \ref{thm:AISexceptional} is not true for arbitrary affine subvarieties. This follows from a recent result of Wei-Yang \cite{WeiYan} on eigenform loci in $\Hc(1,1)$.

\begin{thm}[\cite{WeiYan}, Theorem 1.2]\label{thm:WeiYan}
    Suppose $D > 0$ is a non-square discriminant of a real quadratic order, and let $\Ec_D(1,1) \subseteq \Hc(1,1)$ be the associated eigenform locus. Then unless $D = 5$ and $X$ lies in the decagon Veech curve $\Vc_5 \subseteq \Ec_5(1,1)$,
    \begin{equation*}
        \dim_H \NE(X) = \frac{1}{2}.
    \end{equation*}
\end{thm}

We remark that $\Ec_D(1,1)$ contains a dense set of Veech surfaces if and only if $D$ is a square, and for $D \ne 5$ squarefree the locus $\Ec_D(1,1)$ contains no Veech curves: $\Ec_D(1,1)$ is arithmetic if and only if $D$ is square. Thus combining Theorems \ref{thm:NE}, \ref{thm:AISexceptional} and \ref{thm:WeiYan} with the classification of orbit-closures in genus 2 due to McMullen \cite{McM} yields the following corollary.

\begin{cor}\label{cor:genus2classification}
    Suppose $\Lc \subseteq \Omega \Mc_2$ is an affine subvariety. Then $\Lc$ contains a residual set of surfaces satisfying $\dim_H \NE(X) = 0$ if and only if $\Lc$ is densely foliated by Veech curves. More precisely, exactly one of the following holds.
    \begin{enumerate}
        \item $\Lc \subseteq \Omega \Mc_2$ is a Veech curve, in which case $\NE(X)$ is countable for every $X \in \Lc$.
        \item $\Lc = \Hc(2)$ is a full stratum, in which case $\dim_H \NE(X) = \frac{1}{2}$ generically, and there exists a residual subset $\Zc \subseteq \Hc(2)$ with $\dim_H \NE(X) = 0$ for all $X \in \Zc$.
        \item $\Lc = \Ec_D(1,1)$ is an eigenform locus for $D = d^2$ square, and there exists a residual subset $\Zc \subseteq \Ec_D(1,1)$ with $\dim_H \NE(X) = 0$ for all $X \in \Zc$. If $D = 4$, then $\dim_H \NE(X) = \frac{1}{2}$ generically by \cite{Che}, \cite{Che3}.
        \item $\Lc = \Ec_D(1,1)$ is an eigenform locus for $D$ non-square, in which case either $D \ne 5$ and every $X \in \Ec_D(1,1)$ satisfies $\dim_H \NE(X) = \frac{1}{2}$, or $D=5$ and every non-Veech surface $X \in \Ec_5(1,1)$ satisfies $\dim_H \NE(X) = \frac{1}{2}$.
        \item $\Lc = \Hc(1,1)$ is a full stratum, in which case $\dim_H \NE(X) = \frac{1}{2}$ generically, and there exists a residual subset $\Zc \subseteq \Hc(1,1)$ with $\dim_H \NE(X) = 0$ for all $X \in \Zc$.
    \end{enumerate}
\end{cor}

It is likely that the methods of \cite{Che3} (or alternatively, the methods of this paper combined with the boundary decomposition of $\Ec_D(1,1)$ due to Bainbridge-Smillie-Weiss \cite{BaiSmiWei}) can be extended to show $\dim_H \NE(X) = \frac{1}{2}$ generically in $\Ec_{D}(1,1)$ for all square $D$. In view of this, alongside the other results of this section, it is tempting to conjecture the following two statements.

\begin{statement}\label{statement:NEsubvariety}
    If $\Lc$ is an affine subvariety which is not Veech, then $\dim_H \NE(X) = \frac{1}{2}$ for almost every $X \in \Lc$.
\end{statement}

\begin{statement}\label{statement:NEnonarithmetic}
    If $\Lc$ is nonarithmetic, then $\dim_H \NE(X) = \frac{1}{2}$ for every $X \in \Lc$ with dense orbit-closure.
\end{statement}

However, both of the above statements are refuted by Theorem \ref{thm:interestingAIS} combined with Masur's criterion. To prove Theorem \ref{thm:interestingAIS}, we modify a construction originally due to Smillie-Weiss \cite{SmiWei}. Suppose $\Lc_1 \subseteq \Omega \Mc_{h}$ is a locus of branched covers of some subvariety $\Lc_0 \subseteq \Omega \Mc_g$, branched over $n \ge 1$ points. That is, each surface $X \in \Lc_1$ is naturally a branched cover $\pi \colon X \to Y$ of a surface $Y \in \Lc_0$, and the number of points on $Y$ where this cover is branched is $n$.

Let $\Qc_g$ denote the moduli space of genus $g$ \textit{quadratic differentials}, and $\Qc_{g,n}$ the space of quadratic differentials with $n$ marked points; for each $a$, let $\Qc_g^a$ denote the area-$a$ locus. Since $\Qc_g^a$ is naturally an $\S^{6g-7}$-bundle over $\Mc_g$ for any choice of area $a$ by the identification $\Qc_g \cong T^*\Mc_g$, the forgetful map $F \colon \Qc_g^a \to \Mc_g$ given by forgetting the quadratic differential is proper. The following is a summary of Smillie-Weiss \cite[Propositions 6-8]{SmiWei}.

\begin{prop}[\cite{SmiWei}]
     There exists a moduli space $\Qc(\pi)$ of degree-$d$ branched covers over $\Qc_g$ with branching data $\pi$, equipped with a $\SL_2(\R)$-action. We have a diagram of $\SL_2(\R)$-equivariant continuous maps:
     \begin{equation*}
         \begin{tikzcd}
             \Qc^{da}(\pi) \ar[r, "R"] \ar[d, "\Pi"'] & \Qc_h^{da} \\
             \Qc_{g,1}^{a} \ar[d, "U"'] & \\
             \Qc_g^a
         \end{tikzcd}
     \end{equation*}
     The maps $\Pi,U$ are both proper for every $a > 0$.
\end{prop}

\begin{prop}\label{prop:weirdbranchedcovers}
    Assume that $\Lc_0$ is an affine subvariety, and $\Lc_1$ is a locus of branched covers of $\Lc_0$, branched over a single point. Then $\Div(X) \subseteq \Div(Y)$ for any $\pi \colon X \to Y$ with $X \in \Lc_1$, $Y \in \Lc_0$.
\end{prop}
\begin{proof}
    Let $X \in \Lc_1^{da}$ be a branched cover of $Y \in \Lc_0^a$; by making a choice of covering $\pi$, we will identify $(X,\pi)$ with its image in $\Qc^{da}(\pi)$, and also identify $Y$ with its image in $\Qc_g^a$. We would like to show $\Div(X) \subseteq \Div(Y)$.

    To show this, assume $\theta \notin \Div(Y)$. By properness of the map $F$, the trajectory $\{g^tr_\theta Y\}_{t > 0}$ is recurrent in $\Qc_g^a$, meaning that there is some compact set $K \subseteq \Qc_g^a$ for which $g^tr_\theta Y \in K$ for arbitrarily large $t$. Since $\Pi,U$ are both proper, the set $\Tilde{K} = \Pi^{-1}(U^{-1}(K))$ is compact in $\Qc^{da}(\pi)$, and $\SL_2(\R)$-equivariance of the maps implies $g^tr_\theta (X,\pi) \in \Tilde{K}$ for arbitrarily large $t$, and so $(X,\pi)$ is recurrent to $\Tilde{K}$. The map $\Qc(\pi) \to \Qc_h^{da} \to \Mc_h$ given by applying $R$ and forgetting the quadratic differential is continuous, so $\{g^tr_\theta (X,\pi)\}_{t > 0}$ projects to a recurrent orbit in $\Mc_h$, as desired.
\end{proof}

\begin{proof}[Proof of Theorem \ref{thm:interestingAIS}]
    Let $\Lc_0 = \Vc$ be a Veech curve of genus $g \ge 2$, and take $\Lc_1$ as in Proposition \ref{prop:weirdbranchedcovers}. Since branch points of this locus are allowed to vary freely, $\Lc_1$ is a rank-1, rel-1 subvariety, and therefore is not Veech. It is straightforward to show that $\kbf(\Lc_1) = \kbf(\Lc_0)$ for any branched covering construction. Now, repeat this construction $s$ times, obtaining a sequence $\Lc_1,...,\Lc_s$ of affine subvarieties, with $\Lc_j$ being a locus of branched covers over $\Lc_{j-1}$, branched over a single point. Then $\rk \Lc_s = 1$ and $\rel \Lc_s = s$. Moreover, by Veech \cite{Vee}, every $Y \in \Vc$ satisfies $\Div(Y) = \NM(Y)$, and since $\NM(Y)$ is countable we are done.
\end{proof}

\begin{rmk}
    The original construction of Smillie-Weiss \cite{SmiWei} already yields a dense set of counterexamples to Statement \ref{statement:NEnonarithmetic}.
\end{rmk}

\printbibliography
\end{document}